\documentclass[11pt]{article}
\usepackage{amsmath}
\usepackage{xcolor}
\usepackage{amssymb}
\usepackage{mathrsfs}
\usepackage{amsthm}
\usepackage{mathtools}
\usepackage{booktabs}
\usepackage[unicode,hidelinks]{hyperref}
\usepackage{array}
\usepackage[margin=1in]{geometry}
\usepackage{setspace}
\usepackage{needspace}
\allowdisplaybreaks[2]
\usepackage{braket}
\usepackage{stmaryrd}
\input{Ustmry.fd}
\DeclareFontShape{U}{stmry}{b}{n}{<->ssub * stmry/m/n}{}
\usepackage[nottoc]{tocbibind}
\usepackage[titletoc,title]{appendix}
\usepackage{float}
\usepackage[shortlabels,inline]{enumitem}
\setlist[enumerate]{leftmargin=*,labelsep=0.6em}
\usepackage{cleveref}
\usepackage{bm}
\usepackage{cancel}
\usepackage{empheq}
\usepackage{tikz}
\newcommand\abs[1]{\left\lvert #1 \right\rvert}
\newcommand\norm[1]{\left\lVert #1 \right\rVert}
\newcommand\widecdot{\,\cdot\,}
\newcommand\seq[1]{\left\{ #1 \right\}}

\def\T{\mathrm{T}}

\def\dd{\mathrm{d}}
\makeatletter
\newcommand{\xlongequal}[2][]{\ext@arrow 0055{\arrowfill@\Relbar\Relbar\Relbar}{#1}{#2}}
\makeatother

\let\div\rest
\DeclareMathOperator{\div}{div}

\DeclareMathOperator{\supp}{supp}
\renewcommand{\restriction}{\mathord{\rvert}}

\def\Xint#1{\mathchoice
	{\XXint\displaystyle\textstyle{#1}}%
	{\XXint\textstyle\scriptstyle{#1}}%
	{\XXint\scriptstyle\scriptscriptstyle{#1}}%
	{\XXint\scriptscriptstyle\scriptscriptstyle{#1}}%
	\!\int}
\def\XXint#1#2#3{{\setbox0=\hbox{$#1{#2#3}{\int}$ }
		\vcenter{\hbox{$#2#3$ }}\kern-.59\wd0}}

\def\dashint{\,\Xint-}

\newtheorem{lemma}{Lemma}[section]
\newtheorem{theorem}{Theorem}[section]

\newtheorem{lemmacorollary}[lemma]{Corollary}
\crefname{lemmacorollary}{corollary}{corollaries}
\Crefname{lemmacorollary}{Corollary}{Corollaries}
\newtheorem{proposition}{Proposition}[section]

\theoremstyle{remark}
\newtheorem{remark}{Remark}[section]

\newcounter{marnote}

\numberwithin{equation}{section}
\title{\resizebox{\textwidth}{!}{\textbf{Optimal Sobolev Trace Inequalities on Manifolds with Boundary}}}
\author{Qinfeng Jiang \and Xuanlin Shu \and Hua-Yang Wang\footnote{H.-Y. Wang was partially supported by NSFC 12601183.}}
\date{}
\begin{document}
	\maketitle
	
	\begin{abstract}
		For $n\ge2$ and $1<p<n$, we determine the optimal range of powers $\theta>0$ for which every smooth compact Riemannian $n$-manifold $(\mathcal{M},g)$ with nonempty smooth boundary admits a finite constant $A\ge0$ such that
		\[
		\norm{u}_{L^q(\partial \mathcal{M})}^\theta
		\le K^\theta\norm{\nabla_g u}_{L^p(\mathcal{M})}^\theta
		+A\norm{u}_{L^p(\partial \mathcal{M})}^\theta
		,\quad \forall u\in W^{1,p}(\mathcal{M}),
		\]
		where $q\coloneqq p(n-1)/(n-p)$ and $K$ is the best constant in the trace inequality on the half-space.
		For $p=2$, our results recover the sharp trace inequality of Li--Zhu [\emph{Comm.\ Pure Appl.\ Math.} \textbf{50} (1997), 449--487] and show that the power $\theta=2$ is optimal.
	\end{abstract}
	
	
	\section{Introduction}
	\subsection{Background and main results}
	
	Let $n\ge2$ and $1<p<n$. Set
	\[
	q\coloneqq \frac{p(n-1)}{n-p},\qquad p^*\coloneqq \frac{np}{n-p}.
	\]
	The sharp Sobolev trace inequality on the half-space $\mathbb R^n_+\coloneqq \mathbb R^{n-1}\times(0,\infty)$ is
	\begin{equation}\label{sharp-half-trace}
		\norm{u}_{L^q(\partial\mathbb R^n_+)}
		\le K\norm{\nabla u}_{L^p(\mathbb R^n_+)},
		\quad \forall u\in \dot{W}^{1,p}(\mathbb R^n_+)\coloneqq \{u \in L^{p^*}(\mathbb R^n_+): \nabla u \in L^p(\mathbb R^n_+)\},
	\end{equation}
	where the boundary term is understood in the trace sense.
	Lions \cite{Lions} used concentration--compactness to prove that the best constant \(K=K(n,p)\) is attained.
	For $p=2$, Escobar \cite{Escobar1988} and Beckner \cite{Beckner1993}  independently found the sharp constant and the extremals.
	For general $1<p<n$, Nazaret \cite{Nazaret} proved \eqref{sharp-half-trace} by a mass transportation method and Maggi--Neumayer \cite{MN} showed that the extremals are exactly the nonzero multiples of
	\[
	U_{\lambda,\xi}(y,t)
	\coloneqq \frac{\lambda^{\alpha/p}}{\bigl(\abs{y-\xi}^2+(t+\lambda)^2\bigr)^{\alpha/2}},
	\quad \alpha\coloneqq \frac{n-p}{p-1},\quad \xi\in\mathbb R^{n-1},\quad \lambda>0.
	\]
	Note $\alpha$ is the decay exponent of the fundamental solution of the Euclidean $p$-Laplacian.
	Fern\'andez Bonder--Saintier \cite{BonderSaintier} obtained
	\[
	K(n,p)
	=\left[\frac{p-1}{(n-p)\sqrt{\pi}}
	\bigg(
	\frac{\Gamma\bigl(p(n-1)/(2(p-1))\bigr)}
	{\Gamma\bigl((n-1)/(2(p-1))\bigr)}
	\bigg)^{\frac{1}{n-1}} \right]^{\frac{p-1}{p}},
	\]
	where $\Gamma$ is the gamma function.
	
	Throughout the paper, \((\mathcal M,g)\) denotes a smooth compact Riemannian \(n\)-manifold with nonempty
	smooth boundary.
	For $n\ge3$ and $p=2$, Li--Zhu \cite{LiZhu} proved that there is a finite constant $A=A(\mathcal{M},g)\geq 0$ such that
	\begin{equation}\label{intro:li-zhu}
		\norm{u}_{L^{2(n-1)/(n-2)}(\partial \mathcal{M})}^2
		\le K^2\norm{\nabla_g u}_{L^2(\mathcal{M})}^2
		+A\norm{u}_{L^2(\partial \mathcal{M})}^2,\quad \forall u\in H^1(\mathcal{M}).
	\end{equation}
	Adimurthi--Yadava \cite{AdimurthiYadava} had already proved
	\eqref{intro:li-zhu} on smooth bounded domains in $\mathbb R^n$, $n\ge5$.
	Jin--Xiong \cite{JinXiongWeighted} proved weighted analogues of \eqref{intro:li-zhu}.
	For $n\ge5$, Jin--Xiong \cite{JinXiong} added a sharp boundary mean curvature term to improve \eqref{intro:li-zhu}.
	For $1<p<n$, Biezuner \cite{B} showed that for any $\varepsilon>0$, there is a
	constant $A_\varepsilon=A_\varepsilon(\mathcal{M},g,p)\ge 0$ so that
	\begin{equation}\label{intro:epsilon}
		\norm{u}_{L^q(\partial \mathcal{M})}^p
		\le (K^p+\varepsilon)\norm{\nabla_g u}_{L^p(\mathcal{M})}^p
		+A_\varepsilon\norm{u}_{L^p(\partial \mathcal{M})}^p,
		\quad \forall u\in W^{1,p}(\mathcal{M}).
	\end{equation}
	Biezuner also proved that $K^p$ is the infimum of the first constant in \eqref{intro:epsilon},
	but it is not clear from this estimate whether $A_\varepsilon$ can be chosen
	uniformly bounded as $\varepsilon\to0$.
	
	Our first result determines the range of $p$ for which one can take $\varepsilon=0$ in \eqref{intro:epsilon}.
	
	\begin{theorem}\label{intro:natural-power}
		Let \(n\ge2\) and \(1<p<n\).
		Every such manifold $(\mathcal M,g)$ admits a finite constant
		$A_0=A_0(\mathcal M,g,p)\ge0$ for which \eqref{intro:epsilon} holds with
		$\varepsilon=0$ and $A_\varepsilon=A_0$ if and only if $p\le2$ or $p>(n+1)/2$.
	\end{theorem}
	
	Indeed, we will prove a more general result.
	For each $1<p<n$, we determine the full range of powers $\theta>0$ for which
	every such $(\mathcal{M},g)$ admits a finite constant
	$A=A(\mathcal{M},g,p,\theta)\ge0$ such that
	\begin{equation}\label{integrated:Ptheta}
		\norm{u}_{L^q(\partial \mathcal{M})}^\theta
		\le K^\theta\norm{\nabla_g u}_{L^p(\mathcal{M})}^\theta
		+A\norm{u}_{L^p(\partial \mathcal{M})}^\theta,
		\quad \forall u\in W^{1,p}(\mathcal{M}).
	\end{equation}
	On a closed Riemannian $n$-manifold $(\mathcal{N},h)$, the analogous problem
	is to determine the powers $\theta>0$ for which there exists a finite
	$A = A(\mathcal{N},h,p,\theta)\ge0$ such that
	\[
	\norm{u}_{L^{p^*}(\mathcal{N})}^\theta
	\le S^\theta\norm{\nabla_h u}_{L^p(\mathcal{N})}^\theta
	+A\norm{u}_{L^p(\mathcal{N})}^\theta,
	\quad \forall u\in W^{1,p}(\mathcal{N}).
	\]
	Here $S=S(n,p)$ is the sharp Sobolev constant computed independently by Aubin \cite{Aubin1976} and Talenti \cite{Talenti1976}.
	For $p=2$, Hebey--Vaugon \cite{HebeyVaugon} established this inequality
	with $\theta=2$.
	Aubin--Li \cite{AubinLi} and Druet \cite{Druet1999} independently extended this result to the full range \(1<p<n\) with \(\theta=\min\{p,2\}\).
	Aubin--Li \cite{AubinLi} also obtained larger powers in certain ranges of $(n,p)$. For $2<p<\sqrt n$, Druet \cite{Druet1998} showed that the sharp inequality at power $p$ fails if the scalar curvature is positive somewhere.
	We will return to this problem in a subsequent paper.
	Recently, similar questions concerning sharp Sobolev inequalities on the standard sphere under the first moment constraint have been studied
	by the third author with Frank, Jin and Xiong \cite{FrankJinWangXiong}.
	
	If \eqref{integrated:Ptheta} holds at $\theta_0>0$ with constant $A$,
	then it holds at each $0<\theta\le\theta_0$ with constant $A^{\theta/\theta_0}$,
	since $(a+b)^r\le a^r+b^r$ for $a,b\ge0$ and $0<r\le1$.
	We therefore define
	\[
	\Theta(n,p)\coloneqq
	\sup\bigl\{\theta>0:\text{ for every }(\mathcal M,g),\
	\eqref{integrated:Ptheta}\text{ holds for some finite }A\ge0\bigr\}.
	\]
	We determine $\Theta(n,p)$ and whether \eqref{integrated:Ptheta}
	holds at the endpoint $\theta=\Theta(n,p)$.
	
	\begin{theorem}\label{integrated:main}
		Let $n\ge2$ and $1<p<n$. For $n\ge3$,
		\begin{equation}\label{integrated:classification-high}
			\Theta(n,p)=
			\begin{cases}
				\begin{aligned}
					&q= \displaystyle\frac{p(n-1)}{n-p}, && 1<p\le2-\dfrac1n,\\[2pt]
					&\displaystyle\frac{p}{p-1}, && 2-\dfrac1n<p<\dfrac{1+\sqrt{4n-3}}2,\\[2pt]
					&\displaystyle\frac{p(n-p)}{p(n-p)-(p-1)^2}, && \dfrac{1+\sqrt{4n-3}}2\le p\le\dfrac{n+1}{2},\\[2pt]
					&p, && \dfrac{n+1}{2}<p<n,
				\end{aligned}
			\end{cases}
		\end{equation}
		and for $n=2$,
		\begin{equation}\label{integrated:classification-plane}
			\Theta(2,p)=
			\begin{cases}
				\begin{aligned}
					&q=\displaystyle\frac{p}{2-p}, && 1<p\le\sqrt2,\\[2pt]
					&\displaystyle\frac1{p-1}, && \sqrt2<p<\dfrac{1+\sqrt5}{2},\\[2pt]
					&p, && \dfrac{1+\sqrt5}{2}\le p<2.
				\end{aligned}
			\end{cases}
		\end{equation}
		Every such manifold $(\mathcal M,g)$ admits a finite constant
		$A=A(\mathcal M,g,p,\theta)\ge0$ for which \eqref{integrated:Ptheta} holds if and only if
		\begin{equation*}
			\begin{cases}
				\begin{aligned}
					&0< \theta < p=\Theta(n,p), && \text{for}~~ n\ge 4,~p=\displaystyle\frac{n+1}{2},\\
					&0< \theta \leq \Theta(n,p), && \text{otherwise}.
				\end{aligned}
			\end{cases}
		\end{equation*}
	\end{theorem}
	
	\begin{remark}
		Theorem~\ref{intro:natural-power} follows by taking $\theta=p$ in Theorem~\ref{integrated:main}.
		For $p=2$ and $n\ge3$, the admissible range is $0<\theta\le2$.
		At $\theta=2$, \eqref{integrated:Ptheta} recovers \eqref{intro:li-zhu}, proved by Li--Zhu~\cite{LiZhu}.
	\end{remark}
	
	\begin{remark}
		Since $\Theta(n,p)>1$ for every $n\ge2$ and $1<p<n$,
		Theorem~\ref{integrated:main} at $\theta=1$ gives
		\[
		\norm{u}_{L^q(\partial\mathcal M)}
		\le K\norm{\nabla_g u}_{L^p(\mathcal M)}
		+A\norm{u}_{L^p(\partial\mathcal M)},\quad \forall u\in W^{1,p}(\mathcal{M}),
		\]
		with a finite $A=A(\mathcal M,g,p)$.
	\end{remark}
	
	\begin{remark}
		The first constant $K^\theta$ is sharp on each fixed $(\mathcal{M},g)$.
		Indeed, suppose \eqref{integrated:Ptheta} holds with $\widetilde K \geq 0$ in place of $K^\theta$.
		We raise this inequality to the power $p/\theta$.
		For $\theta\ge p$, we use $(a+b)^{p/\theta}\le a^{p/\theta}+b^{p/\theta}$ for $a,b\ge0$;
		for $\theta<p$, we use Young's inequality.
		Thus, for every $\varepsilon>0$, there is a finite constant $C_\varepsilon\ge0$ such that
		\[
		\norm{u}_{L^q(\partial\mathcal M)}^p
		\le(\widetilde K^{p/\theta}+\varepsilon)\norm{\nabla_g u}_{L^p(\mathcal M)}^p
		+C_\varepsilon\norm{u}_{L^p(\partial\mathcal M)}^p,\quad \forall u\in W^{1,p}(\mathcal{M}).
		\]
		If $\widetilde K<K^\theta$, taking $\varepsilon=(K^p-\widetilde K^{p/\theta})/2$
		would give $K^p\le\widetilde K^{p/\theta}+\varepsilon<K^p$ by Biezuner \cite[Proposition~2]{B}.
	\end{remark}
	
	\begin{remark}\label{manifold:components}
		We will obtain all upper bounds on the admissible powers by considering Euclidean balls. In particular, $\Theta(n,p)\le q$. By Minkowski's inequality, it therefore suffices to consider the case when $\mathcal M$ is connected.
	\end{remark}
	
	\subsection[Notation and conventions]{Notation and conventions}
	
	We assume that $n\ge2$ and $1<p<n$ throughout. For each such $(n,p)$, set
	\[
	q\coloneqq \frac{p(n-1)}{n-p},\qquad
	p^*\coloneqq \frac{np}{n-p},\qquad
	\alpha\coloneqq \frac{n-p}{p-1},
	\]
	and let $K=K(n,p)$ denote the sharp constant in \eqref{sharp-half-trace}.
	
	We also assume that $(\mathcal M,g)$ is a smooth compact connected Riemannian $n$-manifold
	with nonempty smooth boundary, as explained in Remark~\ref{manifold:components}.
	Write $\nabla_g$, $\div_g$, and $\abs{\widecdot}_g$ for the gradient, divergence, and pointwise norm with respect to $g$.
	We use $\dd v_g$ and $\dd\sigma_g$ for volume and boundary measure,
	$\abs{\Gamma}_g$ for the surface measure of a boundary portion $\Gamma$,
	and $\nu$ for the outward unit normal.
	The $p$-Laplacian associated with $g$ is
	\[
	\Delta_{p,g}u\coloneqq\div_g\bigl(\abs{\nabla_g u}_g^{p-2}\nabla_g u\bigr),
	\]
	and we use the convention $\abs{0}^{p-2}0=0$ when $1<p<2$.
	Lebesgue, Sobolev, and H\"older spaces on $\mathcal M$ and $\partial\mathcal M$ are defined using $g$ and its induced boundary metric, respectively; boundary values are understood as traces.
	The intrinsic distances on $\mathcal M$ and $\partial\mathcal M$ are $d_g$ and $d_{\partial\mathcal M}$, and
	$\mathcal B_r(P)$ denotes the geodesic ball of radius $r$ centered at $P\in \mathcal{M}$.
	
	For $x=(y,t)\in\mathbb R^{n-1}\times\mathbb R$ and $r>0$, write
	\[B_r\coloneqq \{x:\abs{x}<r\}\quad \text{and} \quad B_r^+\coloneqq B_r\cap\{t>0\}.\]
	The flat and spherical boundary portions are denoted by
	\[
	\partial'B_r^+\coloneqq \{(y,0):\abs{y}<r\}\quad \text{and}\quad
	\partial''B_r^+\coloneqq \partial B_r\cap\{t\ge0\}.
	\]
	We write $\nabla$ and $\Delta_p$ for the Euclidean gradient and $p$-Laplacian, respectively.
	
	We write $f_+\coloneqq\max\{f,0\}$. Unless otherwise stated, $c,C>0$  denote constants that may change from line to line.
	
	\subsection[Proof strategy]{Proof strategy}
	
	We first derive restrictions on $\theta$ by considering the Euclidean unit ball $B\coloneqq B_1$.
	For $u\in W^{1,p}(B)$ with nonzero trace, set
	\[
	\mathcal Q_\theta(u)\coloneqq
	\frac{\norm{u}_{L^q(\partial B)}^\theta-K^\theta\norm{\nabla u}_{L^p(B)}^\theta}
	{\norm{u}_{L^p(\partial B)}^\theta}.
	\]
	If \eqref{integrated:Ptheta} holds on $\overline B$ with constant $A$, then $\mathcal Q_\theta(u)\le A$ for all such $u$.
	We evaluate $\mathcal Q_\theta$ on functions of the form
	\[
	(u_\lambda+a)_+,\qquad \text{where}\quad
	u_\lambda(x)\coloneqq \lambda^{\alpha/p}\abs{x-(1+\lambda)e_n}^{-\alpha},
	\qquad 0<\lambda<1/2,
	\]
	and $a\in\mathbb{R}$ may depend on $\lambda$.
	Suitable choices of $\lambda$ and $a$ will
	make $\mathcal Q_\theta((u_\lambda+a)_+)$ arbitrarily large, yielding the necessary restrictions on $\theta$ in Theorem~\ref{integrated:main}; see Section~\ref{sec:counterexamples}.
	
	For simplicity, we outline the sufficiency argument only for Theorem~\ref{intro:natural-power},
	that is, the case $\theta=p$. 
	The full range of powers is treated in Section~\ref{integrated:completion}.
	
	Suppose that \eqref{integrated:Ptheta} fails on $(\mathcal M,g)$ at $\theta=p$ for every finite $A\ge0$.
	Equivalently, for every $j\in\mathbb N$,
	\[
	\mu_{j,p}\coloneqq\inf_{\substack{u\in W^{1,p}(\mathcal M)\\\norm{u}_{L^q(\partial\mathcal M)}=1}}
	\Bigl(K^p\norm{\nabla_g u}_{L^p(\mathcal M)}^p
	+j\norm{u}_{L^p(\partial\mathcal M)}^p\Bigr)<1.
	\]
	By Proposition~\ref{manifold:minimizers}, for all sufficiently large $j$,
	$\mu_{j,p}$ is attained by a positive minimizer $u_j\in W^{1,p}(\mathcal M)$ satisfying
	\[
	\begin{cases}
		\begin{aligned}
			-\Delta_{p,g}u_j&=0, && \text{in }\mathcal M,\\[2pt]
			K^p\abs{\nabla_gu_j}_g^{p-2}\partial_\nu u_j+ju_j^{p-1}
			&=\mu_{j,p}u_j^{q-1}, && \text{on }\partial\mathcal M.
		\end{aligned}
	\end{cases}
	\]
	Let $P_j\in\partial\mathcal M$ be a maximum point of $u_j$ and set
	$\lambda_j\coloneqq u_j(P_j)^{-p/(n-p)}$.
	Proposition~\ref{manifold:minimizers} also gives $\lambda_j\to0$ and $j\lambda_j^{p-1}\to0$.
	The blow-up analysis in the proof of Proposition~\ref{manifold:concentration} shows that, along a subsequence,
	the minimizers rescaled at $P_j$ on scale $\lambda_j$ converge locally uniformly to an extremal for
	\eqref{sharp-half-trace}.
	
	Set $m\coloneqq\min\{\alpha,p-1\}$.
	If $p\in(1,2)\cup((n+1)/2,n)$, or if $n\ge4$ and $p=2$, we prove
	\begin{equation}\label{intro:boundary-term-bounds}
		c\lambda_j^m j^{m/(p-1)}
		\le j\norm{u_j}_{L^p(\partial\mathcal M)}^p
		< 1-K^p\norm{\nabla_g u_j}_{L^p(\mathcal M)}^p
		\le C\lambda_j^m,
	\end{equation}
	where $c,C>0$ are independent of $j$. These bounds are impossible for large $j$ after cancelling $\lambda_j^m$.
	For $n=3$ and $p=2$, we prove
	\[
	cj\lambda_j\ln\frac1{j\lambda_j}
	\le j\norm{u_j}_{L^2(\partial\mathcal M)}^2
	< 1-K^2\norm{\nabla_g u_j}_{L^2(\mathcal M)}^2
	\le C\lambda_j\ln\frac1{\lambda_j},
	\]
	which implies $-\ln (j\lambda_j)\le C\ln j/(cj-C)\to0$, contradicting $j\lambda_j\to0$.
	
	When $\theta=p=2$, we recover the inequality~\eqref{intro:li-zhu} of
	Li--Zhu~\cite[Theorem 0.1]{LiZhu}.
	Their proof also uses blow-up analysis and compares upper and lower bounds for a localized version of $j\norm{u_j}_{L^2(\partial\mathcal M)}^2$ in \eqref{intro:boundary-term-bounds} to obtain a contradiction.
	For $n\ge4$, the lower bound follows from convergence to a half-space extremal; for $n=3$, it follows from a comparison argument.
	The upper bound is obtained in two stages.
	First, they divide the original minimizer $u_j$ by a positive harmonic weight $\phi_j$ constructed from a Green
	function.
	A conformal change of metric gives an elliptic equation for
	$u_j/\phi_j$, to which Moser iteration applies, yielding $u_j/\phi_j\le C$ and hence
	pointwise upper bounds for $u_j$.
	Standard elliptic estimates then give decay bounds for the derivatives of $u_j$. Second, these bounds control the error terms in a local Pohozaev identity, yielding the upper bound for the localized version of $j\norm{u_j}_{L^2(\partial\mathcal M)}^2$.
	
	Our approach gives the lower bound directly from the definitions of $P_j$ and $\lambda_j$ when $\alpha>p-1$, while an annular lower barrier is needed when $\alpha\le p-1$.
	For the upper bound, we construct $p$-Laplacian barriers in place of the linear quotient argument.
	We combine the resulting pointwise bounds with a weighted gradient estimate and the sharp half-space trace inequality
	\eqref{sharp-half-trace} to obtain the upper bound for $j\norm{u_j}_{L^p(\partial\mathcal M)}^p$, in place of the local Pohozaev argument.
	
	\medskip\noindent\textbf{AI declaration.}
	During the preparation of this paper, the authors used GPT-6 Astra and GPT-6.1 Sol to explore and check mathematical calculations involving the test functions on the unit ball and the error estimates in the barrier constructions. The shape of the test functions was suggested by the authors.
	The AI tools also assisted with language editing and proof organization. The authors have verified all results and take full responsibility for all mathematical content in this paper.

	\section{Preliminaries}
	For a Lipschitz domain $\Omega\subset\mathcal M$, let
	$\Gamma\subset\partial\Omega\cap\partial\mathcal M$ denote a boundary portion.
	For $u\in W^{1,p}(\Omega)$ and $f\in L^{q/(q-1)}(\Gamma)$, the weak formulation of
	\[
	\begin{cases}
		\begin{aligned}
			-\Delta_{p,g}u&\le0, && \text{in }\Omega,\\[2pt]
			\abs{\nabla_g u}_g^{p-2}\partial_\nu u&\le f, && \text{on }\Gamma
		\end{aligned}
	\end{cases}
	\]
	is
	\[
	\int_\Omega\abs{\nabla_g u}_g^{p-2}
	\langle\nabla_g u,\nabla_g\phi\rangle_g\,\dd v_g
	\le\int_{\Gamma}f\phi\,\dd\sigma_g,\quad\forall\,\phi\in W^{1,p}(\Omega), ~\phi\ge 0, ~\phi\restriction_{\partial\Omega\setminus\Gamma}=0.
	\]
	The analogous convention applies with $\ge$; for equality, test functions may have either sign.
	
	We first recall some standard inequalities.
	Fix $1<p<n$ and let $\Omega\subset\mathcal M$ be a Lipschitz domain.
	The Sobolev and trace inequalities are
	\begin{equation}\label{manifold:global-Sobolev}
		\norm{u}_{L^{p^*}(\Omega)}
		\le C\bigl(\norm{\nabla_g u}_{L^p(\Omega)}
		+\norm{u}_{L^p(\Omega)}\bigr),\quad \forall u\in W^{1,p}(\Omega),
	\end{equation}
	and
	\begin{equation}\label{appendix:bounded-trace}
		\norm{u}_{L^q(\partial\Omega)}
		\le C\bigl(\norm{\nabla_g u}_{L^p(\Omega)}
		+\norm{u}_{L^p(\Omega)}\bigr),\quad \forall u\in W^{1,p}(\Omega),
	\end{equation}
	where $C$ depends only on $\Omega,g,p$.
	If $\Gamma\subset\partial\Omega$ is measurable with $\abs{\Gamma}_g>0$,
	the boundary Poincar\'e inequality is
	\begin{equation}\label{v10:general-boundary-poincare}
		\norm{u}_{L^p(\Omega)}
		\le C\bigl(\norm{\nabla_g u}_{L^p(\Omega)}
		+\norm{u}_{L^p(\Gamma)}\bigr),\quad \forall u\in W^{1,p}(\Omega),
	\end{equation}
	where $C$ may additionally depend on $\Gamma$.
	
	We next recall the following interior and boundary estimates for $p$-harmonic functions.
	
	\begin{lemma}\label{manifold:interior-estimates}
		Let $U\subset \mathcal{M}\setminus\partial \mathcal{M}$ be a domain and $V\Subset U$ a subdomain.
		Suppose $u\in W^{1,p}(U)$ satisfies $\Delta_{p,g}u=0$ in $U$.
		Then there exist $C>0$ and $0<\gamma<1$, depending only on
		$n,p,g,U,V$, such that
		\begin{enumerate}[label=(\roman*),leftmargin=*]
			\item $u$ has a representative in $C^{0,\gamma}(\overline V)$ and
			\[
			\norm{u}_{C^{0,\gamma}(\overline V)}
			\le C\norm{u}_{L^p(U)}.
			\]
			\item If, in addition, $u\ge0$, then
			\[
			\sup_Vu\le C\inf_Vu.
			\]
		\end{enumerate}
	\end{lemma}
	
	\begin{lemma}\label{manifold:boundary-estimates}
		Let $U\subset\mathcal M$ be a domain and $V\Subset U$ a subdomain.
		Set $\Gamma\coloneqq U\cap\partial\mathcal M$ and assume that $\Gamma\ne\varnothing$.
		\begin{enumerate}[label=(\roman*),leftmargin=*]
			\item If $u\in W^{1,p}(U)\cap L^\infty(U)$ and $f\in L^\infty(\Gamma)$ satisfy
			\[
			\begin{cases}
				\begin{aligned}
					\Delta_{p,g}u&=0, && \text{in }U,\\
					\abs{\nabla_g u}_g^{p-2}\partial_\nu u&=f, && \text{on }\Gamma,
				\end{aligned}
			\end{cases}
			\]
			then $u$ has a representative in
			$C^{0,\gamma}(\overline V)$ and
			\[
			\norm{u}_{C^{0,\gamma}(\overline V)}
			\le C\Big(\norm{u}_{L^\infty(U)}
			+\norm{f}_{L^\infty(\Gamma)}^{1/(p-1)}\Big),
			\]
			where $C>0$ and $0<\gamma<1$ depend only on $n,p,g,U,V$.
			\item If $u\in W^{1,p}(U)\cap L^\infty(U)$ and $\beta\in L^\infty(\Gamma)$ satisfy
			\[
			\begin{cases}
				\begin{aligned}
					\Delta_{p,g}u&=0,\quad u\ge0, && \text{in }U,\\
					\abs{\nabla_g u}_g^{p-2}\partial_\nu u&=\beta u^{p-1}, && \text{on }\Gamma,
				\end{aligned}
			\end{cases}
			\] then the continuous representative of $u$ satisfies
			\begin{equation}\label{integrated:harnack-estimate}
				\sup_Vu\le C\inf_Vu,
			\end{equation}
			where $C>0$ depends only on $n,p,g,U,V$, and an upper bound for $\norm{\beta}_{L^\infty(\Gamma)}$.
		\end{enumerate}
	\end{lemma}
	
	The next lemma gives a local $L^\infty$ estimate when the boundary $L^q$-norm is sufficiently small.
	
	\begin{lemma}\label{positive-small-mass-proposition}
		Let $U\subset\mathcal M$ be a domain and $V\Subset U$ a subdomain.
		Set $\Gamma\coloneqq U\cap\partial\mathcal M$ and assume that $\Gamma\ne\varnothing$.
		For every $K_0>0$, there exists
		$\varepsilon_0=\varepsilon_0(\mathcal M,g,p,K_0)>0$ such that
		if $u\in W^{1,p}(U)$ satisfies
		\[
		\begin{cases}
			\begin{aligned}
				-\Delta_{p,g}u&\le0,\quad u\ge0, && \text{in }U,\\
				K_0^p\abs{\nabla_g u}_g^{p-2}\partial_\nu u&\le u^{q-1}, && \text{on }\Gamma,
			\end{aligned}
		\end{cases}
		\]
		and
		\[
		\norm{u}_{L^{p^*}(U)}\le1,\qquad
		\norm{u}_{L^q(\Gamma)}\le\varepsilon_0,
		\]
		then
		\begin{equation}\label{positive-small-mass-bound}
			\norm{u}_{L^\infty(V)}
			\le C\norm{u}_{L^{p^*}(U)},
		\end{equation}
		where $C>0$ depends only on $\mathcal M,g,p,K_0,U,V$.
	\end{lemma}
	
	Lemma~\ref{manifold:interior-estimates} follows from Serrin
	\cite[Theorems~1, 5 and~8]{Serrin}. Lemma~\ref{manifold:boundary-estimates}(i)
	follows from the local boundary estimate in Nittka \cite[proof of Theorem~3.7]{Nittka},
	after a suitable scaling of $(u,f)$. Proofs of Lemma~\ref{manifold:boundary-estimates}(ii)
	and Lemma~\ref{positive-small-mass-proposition} are given in
	Appendix~\ref{appendix:local-pde}.
	
	\begin{remark}
		In Lemmas~\ref{manifold:interior-estimates}--\ref{positive-small-mass-proposition},
		suppose $g_j\to g_\infty$ in $C^1(\overline U)$, where $g_\infty$ is a
		Riemannian metric. With all other parameters fixed, the constants $C$,
		H\"older exponents $\gamma$, and smallness threshold $\varepsilon_0$
		can be chosen independently of $j$.
	\end{remark}

	For the next three lemmas, let $\Omega\subset\mathcal M$ be a Lipschitz domain, and set
	\[
	\Gamma_D\coloneqq\overline{\partial\Omega\setminus\partial\mathcal M}
	\quad\text{and}\quad
	\Gamma_N\coloneqq\partial\Omega\setminus\Gamma_D.
	\]
	
	\begin{lemma}\label{manifold:positive-part}
		Suppose $u\in W^{1,p}(\Omega)\cap L^\infty(\Omega)$ and $f\in L^\infty(\Gamma_N)$ satisfy
		\[
		\begin{cases}
			\begin{aligned}
				-\Delta_{p,g}u&\le0, && \text{in }\Omega,\\[2pt]
				\abs{\nabla_g u}_g^{p-2}\partial_\nu u&\le f, && \text{on }\Gamma_N.
			\end{aligned}
		\end{cases}
		\]
		Then, for every $m\in\mathbb R$, $w\coloneqq(u-m)_+$ satisfies
		\[
		\begin{cases}
			\begin{aligned}
				-\Delta_{p,g}w&\le0, && \text{in }\Omega,\\[2pt]
				\abs{\nabla_g w}_g^{p-2}\partial_\nu w&\le\mathbf1_{\{u>m\}}f, && \text{on }\Gamma_N.
			\end{aligned}
		\end{cases}
		\]
	\end{lemma}
	Lemma~\ref{manifold:positive-part} can be proved by a truncation argument as in \cite[Chapter~3]{HKM}; we omit the details.
	
	The barrier arguments in Section~\ref{review:sec:positive} use the following two comparison principles.
	
	\begin{lemma}\label{lem:boundary-potential-comparison}
		Assume that $\abs{\Gamma_D}_g>0$.
		Suppose 
		$u,v\in W^{1,p}(\Omega)\cap L^\infty(\Omega)$ and $\beta\in L^\infty(\Gamma_N)$ satisfy
		\[
		\begin{cases}
			\begin{aligned}
				-\Delta_{p,g}u&\le0,\quad u\ge0, && \text{in }\Omega,\\
				\abs{\nabla_g u}_g^{p-2}\partial_\nu u&\le\beta u^{p-1}, && \text{on }\Gamma_N,
			\end{aligned}
		\end{cases}
		\]
		and
		\[
		\begin{cases}
			\begin{aligned}
				-\Delta_{p,g}v&\ge0, && \text{in }\Omega,\\[2pt]
				\abs{\nabla_g v}_g^{p-2}\partial_\nu v&\ge\beta v^{p-1}, && \text{on }\Gamma_N,\\[2pt]
				\operatorname*{ess\,inf}_{\Omega}v&>0.
			\end{aligned}
		\end{cases}
		\]
		If $u\le v$ on $\Gamma_D$, then $u\le v$ in $\Omega$.
	\end{lemma}
	
	\begin{proof}
		Let
		\[
		\phi\coloneqq \frac{(u^p-v^p)_+}{\max\{u,v\}^{p-1}}
		\qquad\text{and}\qquad
		\psi\coloneqq \frac{(u^p-v^p)_+}{v^{p-1}}.
		\]
		Since $u\le v$ on $\Gamma_D$, both $\phi$ and $\psi$ have zero trace on $\Gamma_D$.
		Testing the inequalities for $u,v$ with $\phi,\psi$, respectively, yields
		\[
		\int_E\Bigl(
		\abs{\nabla_g u}_g^{p-2}\langle\nabla_g u,\nabla_g\phi\rangle_g
		-\abs{\nabla_g v}_g^{p-2}\langle\nabla_g v,\nabla_g\psi\rangle_g
		\Bigr)\,\dd v_g\le 0,
		\]
		where $E\coloneqq \{u>v\}$.
		Applying Picone's identity \cite[Theorem~1.1]{Picone} on $E$, we obtain
		\[
		\begin{aligned}
			&\abs{\nabla_g u}_g^{p-2}\langle\nabla_g u,\nabla_g\phi\rangle_g
			-\abs{\nabla_g v}_g^{p-2}\langle\nabla_g v,\nabla_g\psi\rangle_g\\
			&\qquad=\left[\abs{\nabla_g u}_g^p
			-\abs{\nabla_g v}_g^{p-2}
			\left\langle\nabla_g v,
			\nabla_g\!\left(\frac{u^p}{v^{p-1}}\right)\right\rangle_g\right]\\
			&\qquad\qquad+\left[\abs{\nabla_g v}_g^p
			-\abs{\nabla_g u}_g^{p-2}
			\left\langle\nabla_g u,
			\nabla_g\!\left(\frac{v^p}{u^{p-1}}\right)\right\rangle_g\right]\ge0,\quad \text{a.e. on }E.
		\end{aligned}
		\]
		The equality case of Picone's identity therefore gives
		$\nabla_g(u/v)=0$ a.e.\ on $E$.
		Applying \eqref{v10:general-boundary-poincare} to $(u/v-1)_+$, we obtain $u\le v$.
	\end{proof}
	
	\begin{lemma}\label{lem:robin-contraction}
		Assume that $\Gamma_N$ and $\Gamma_D$ have positive surface measure.
		Let $E\subset\overline\Omega\setminus\Gamma_D$ be a nonempty compact set.
		Suppose $u\in W^{1,p}(\Omega)\cap C(\overline\Omega)$ satisfies
		\[
		\begin{cases}
			\begin{aligned}
				-\Delta_{p,g}u\le0,\quad u&\ge0, && \text{in }\Omega,\\
				\abs{\nabla_g u}_g^{p-2}\partial_\nu u+u^{p-1}&\le0, && \text{on }\Gamma_N.
			\end{aligned}
		\end{cases}
		\]
		Then there exists $0<c<1$, depending only on $\Omega,g,p,E$, such that
		\[
		\sup_E u\le c\max_{\Gamma_D}u.
		\]
	\end{lemma}
	
	\begin{proof}
		Let $w\in W^{1,p}(\Omega)$ be a weak solution of
		\[
		\begin{cases}
			\begin{aligned}
				\Delta_{p,g}w&=0, && \text{in }\Omega,\\
				\abs{\nabla_g w}_g^{p-2}\partial_\nu w+\abs{w}^{p-2}w&=0, && \text{on }\Gamma_N,\\
				w&=1, && \text{on }\Gamma_D.
			\end{aligned}
		\end{cases}
		\]
		By the comparison principle, $0\le w\le1$.
		By Lemmas~\ref{manifold:interior-estimates}(i)
		and~\ref{manifold:boundary-estimates}(i),
		$w\in C(\overline\Omega\setminus\Gamma_D)$.
		Clearly, $w\not\equiv 1$. We apply the interior Harnack inequality to
		$1-w$ to obtain $w<1$ in $\Omega$.
		
		For $z\coloneqq 1-w$, we have
		\[
		\abs{\nabla_g z}_g^{p-2}\partial_\nu z=w^{p-1}\ge0, \qquad\text{on }\Gamma_N.
		\]
		At any $x_0\in\Gamma_N$, even reflection in
		local boundary coordinates therefore extends $z$ to a nonnegative weak
		supersolution for the reflected coordinate operator, with the same structural
		conditions.
		The weak Harnack inequality \cite[Theorem~3.51]{HKM}, interior positivity,
		and continuity imply $z(x_0)>0$.
		Thus $w<1$ on $\overline\Omega\setminus\Gamma_D$,
		and compactness gives $\max_E w<1$.
		
		Set $M\coloneqq \max_{\Gamma_D}u$.
		Testing the difference of the inequalities for $u$ and $Mw$ with
		$(u-Mw)_+$ gives $u\le Mw$. Hence
		\[
		\sup_E u\le M\max_E w\le c M,
		\qquad 0<c\coloneqq\frac{1+\max_E w}{2}<1.
		\]
		The dependence of $c$ follows from that of $w$.
	\end{proof}

	We conclude this section with an estimate that will be used in Proposition~\ref{manifold:minimizers}.
	
	\begin{lemma}\label{review:lem:trace-energy-defect}
		Let $1<p<n$ and $q\coloneqq p(n-1)/(n-p)$.
		Suppose $v_k\in W^{1,p}(\mathcal{M})$ are nonnegative functions with $\norm{v_k}_{L^q(\partial \mathcal{M})}=1$ such that
		\[
		\begin{aligned}
			v_k&\rightharpoonup v,&&\text{in }W^{1,p}(\mathcal{M}),\\
			v_k&\to v,&&\text{in }L^p(\mathcal{M}),\\
			v_k&\to v,&&\text{in }L^p(\partial \mathcal{M})\text{ and a.e. on }\partial \mathcal{M}.
		\end{aligned}
		\]
		Then
		\begin{equation}\label{review:positive-mass-loss}
			K^p\left(
			\liminf_{k\to\infty}\norm{\nabla_g v_k}_{L^p(\mathcal{M})}^p
			-\norm{\nabla_g v}_{L^p(\mathcal{M})}^p
			\right)
			\ge\left(1-\norm{v}_{L^q(\partial \mathcal{M})}^q\right)^{p/q}\ge0,
		\end{equation}
		where
		$K=K(n,p)$ is the optimal constant in \eqref{sharp-half-trace}.
	\end{lemma}
	
	\begin{proof}
		By Fatou's lemma,
		$\norm{v}_{L^q(\partial \mathcal{M})}\le1$.
		For $m>0$, set
		\[
		v_k^{(m)}\coloneqq\min\{v_k,m\},\qquad
		v^{(m)}\coloneqq\min\{v,m\}.
		\]
		Clearly,
		\[
		\norm{\nabla_g v_k}_{L^p(\mathcal{M})}^p
		=\norm{\nabla_g v_k^{(m)}}_{L^p(\mathcal{M})}^p
		+\norm{\nabla_g(v_k-m)_+}_{L^p(\mathcal{M})}^p.
		\]
		Since $v_k^{(m)}\to v^{(m)}$ in $L^p(\mathcal{M})$ and their gradients are bounded
		in $L^p(\mathcal{M})$, we have $v_k^{(m)}\rightharpoonup v^{(m)}$ in $W^{1,p}(\mathcal{M})$.
		By weak lower semicontinuity,
		\begin{equation}\label{review:truncation-liminf-splitting}
			\liminf_{k\to\infty}\norm{\nabla_g v_k}_{L^p(\mathcal{M})}^p
			\ge\norm{\nabla_g v^{(m)}}_{L^p(\mathcal{M})}^p
			+\liminf_{k\to\infty}\norm{\nabla_g(v_k-m)_+}_{L^p(\mathcal{M})}^p.
		\end{equation}
		On the boundary, it follows from Lebesgue's dominated convergence theorem that
		$v_k^{(m)}\to v^{(m)}$ in $L^q(\partial \mathcal{M})$.
		Using
		\[
		(v_k-m)_+-(v-m)_+
		=(v_k-v)-(v_k^{(m)}-v^{(m)}),
		\]
		and applying the Brezis--Lieb lemma \cite[Theorem~1]{BrezisLieb}
		first to $v_k$ and then to $(v_k-m)_+$, we obtain
		\begin{equation}
			\lim_{k\to\infty}\norm{(v_k-m)_+}_{L^q(\partial \mathcal{M})}^q
			=1-\norm{v}_{L^q(\partial \mathcal{M})}^q
			+\norm{(v-m)_+}_{L^q(\partial \mathcal{M})}^q.
		\end{equation}
		Also, $(v_k-m)_+\to(v-m)_+$ in $L^p(\partial \mathcal{M})$.
		Applying \eqref{intro:epsilon} to $(v_k-m)_+$, we obtain
		\begin{equation}\label{review:tail-biezuner}
			\begin{aligned}
				\norm{\nabla_g(v_k-m)_+}_{L^p(\mathcal{M})}^p
				&\ge\frac{1}{K^p+\varepsilon}
				\Bigl(\norm{(v_k-m)_+}_{L^q(\partial \mathcal{M})}^p-A_\varepsilon\norm{(v_k-m)_+}_{L^p(\partial \mathcal{M})}^p\Bigr).
			\end{aligned}
		\end{equation}
		Taking the lower limit as $k\to\infty$ and combining
		\eqref{review:truncation-liminf-splitting}--\eqref{review:tail-biezuner} gives
		\[
		\begin{aligned}
			\liminf_{k\to\infty}\norm{\nabla_g v_k}_{L^p(\mathcal{M})}^p&\ge\norm{\nabla_g v^{(m)}}_{L^p(\mathcal{M})}^p+\frac{1}{K^p+\varepsilon}
			\left(1-\norm{v}_{L^q(\partial \mathcal{M})}^q
			+\norm{(v-m)_+}_{L^q(\partial \mathcal{M})}^q\right)^{p/q}\\
			&\qquad -\frac{A_\varepsilon}{K^p+\varepsilon}
			\norm{(v-m)_+}_{L^p(\partial \mathcal{M})}^p.
		\end{aligned}
		\]
		As $m\to\infty$, $\nabla_g v^{(m)}\to\nabla_g v$ in $L^p(\mathcal{M})$ and
		$(v-m)_+\to0$ in both $L^p(\partial \mathcal{M})$ and $L^q(\partial \mathcal{M})$.
		Letting $m\to\infty$ and then $\varepsilon\to0$ proves
		\eqref{review:positive-mass-loss}.
	\end{proof}
	
	\section{Necessary conditions}\label{sec:counterexamples}
	
	We prove the necessary conditions in Theorem~\ref{integrated:main} by considering the unit ball $B\coloneqq B_1\subset\mathbb R^n$.
	
	\begin{proposition}\label{necessary:upper-bounds}
		
		Let $n\ge2$, $1<p<n$, and $\theta>0$. Suppose there exists a finite constant $A=A(n,p,\theta)\ge0$ such that \eqref{integrated:Ptheta} holds with $\mathcal M=\overline B$.
		Then $\theta$ does not exceed the right-hand side of \eqref{integrated:classification-high} for $n\ge3$ or \eqref{integrated:classification-plane} for $n=2$, and $\theta<p$ when $n\ge4$ and $p=(n+1)/2$.
		
	\end{proposition}
	
	Fix $\theta>0$ and suppose that \eqref{integrated:Ptheta} holds on $\overline B$ with a finite constant $A=A(n,p,\theta)\ge0$. Then every $u\in W^{1,p}(B)$ with nonzero trace satisfies
	\begin{equation}\label{necessary:general-quotient}
		\mathcal Q_\theta(u)\coloneqq
		\frac{\norm{u}_{L^q(\partial B)}^\theta-K^\theta\norm{\nabla u}_{L^p(B)}^\theta}
		{\norm{u}_{L^p(\partial B)}^\theta}
		\le A.
	\end{equation}
	Thus, to rule out a given $\theta$, it suffices to make $\mathcal Q_\theta$ arbitrarily large. For related trace expansions on domains, see \cite[Section~3]{BonderSaintier}.
	
	Recall $\alpha=(n-p)/(p-1)$ and let $e_n\coloneqq(0,\dots,0,1)$. For $0<\lambda<1/2$, set
	
	\begin{equation*}
		a_\lambda\coloneqq(1+\lambda)e_n\qquad
		\text{and}\quad
		u_\lambda(x)\coloneqq\lambda^{\alpha/p}\abs{x-a_\lambda}^{-\alpha},
		\qquad x\in\overline B.
	\end{equation*}
	The functions $u_\lambda\in C^\infty(\overline B)$ concentrate at $e_n$ on scale $\lambda$ as $\lambda\to0^+$.
	
	We evaluate $\mathcal Q_\theta$ on three families:
	
	\begin{enumerate}[(i)]
		\item $u_\lambda$, in Proposition~\ref{integrated:uncut-negative};
		\item $u_\lambda+\tau$, where $\tau>0$ may depend on $\lambda$, in Proposition~\ref{integrated:q-obstruction};
		\item $(u_\lambda-h_\lambda)_+$ with $h_\lambda>0$ chosen in Proposition~\ref{opt:prop:cutcounter}.
	\end{enumerate}
	
	We begin by deriving the following restrictions on $\theta$ using $u_\lambda$.
	
	\begin{proposition}\label{integrated:uncut-negative}
		Under the assumptions of Proposition~\ref{necessary:upper-bounds}, we have
		\begin{equation}\label{necessary:original-bound}
			\theta\le\frac{p\min\{1,\alpha\}}{\min\{\alpha,p-1\}}.
		\end{equation}
		Moreover, \eqref{necessary:original-bound} is strict whenever $p=(n+1)/2$ and $n\ne3$.
	\end{proposition}
	
	For the proof of Proposition~\ref{integrated:uncut-negative}, set
	\[
	I_s(\lambda)\coloneqq\int_{\partial B}\abs{x-a_\lambda}^{-s}\,\dd\sigma,
	\qquad s>0.
	\]
	Since $\alpha q=n+\alpha$, we have
	\begin{equation}\label{bubble-boundary-terms}
		\norm{u_\lambda}_{L^q(\partial B)}^p=\lambda^\alpha I_{n+\alpha}(\lambda)^{p/q}
		\quad
		\text{and}
		\quad
		\norm{u_\lambda}_{L^p(\partial B)}^p=\lambda^\alpha I_{p\alpha}(\lambda).
	\end{equation}
	On $\partial B$, we have $\nu=x$ and $a_\lambda\cdot x-1=\lambda+\frac12\lambda^2-\frac12\abs{x-a_\lambda}^2$.
	Since $\Delta_pu_\lambda=0$ in $B$ \cite[(1.7)]{MN}, integration by parts gives
	\begin{equation}\label{bubble-energy-identity}
		\begin{aligned}
			\norm{\nabla u_\lambda}_{L^p(B)}^p
			&=\int_{\partial B}u_\lambda\abs{\nabla u_\lambda}^{p-2}\partial_\nu u_\lambda\,\dd\sigma
			=\alpha^{p-1}\lambda^\alpha\int_{\partial B}(a_\lambda\cdot x-1)\abs{x-a_\lambda}^{-n-\alpha}\,\dd\sigma\\
			&=\alpha^{p-1}\lambda^\alpha\left[\left(\lambda+\frac{\lambda^2}{2}\right)I_{n+\alpha}(\lambda)-\frac12 I_{n+\alpha-2}(\lambda)\right].
		\end{aligned}
	\end{equation}
	Set $r\coloneqq\abs{x-e_n}$ on $\partial B$. Then $0\le r\le2$ and $\abs{x-a_\lambda}^2=\lambda^2+(1+\lambda)r^2$.
	Writing $I_s(\lambda)$ as an integral in $r$ and then substituting $r=\lambda R/\sqrt{1+\lambda}$, we obtain
	\begin{equation}\label{radial-integral}
		\begin{aligned}
			I_s(\lambda)
			&=\abs{S^{n-2}}\int_0^2
			\frac{r^{n-2}(1-r^2/4)^{(n-3)/2}}
			{(\lambda^2+(1+\lambda)r^2)^{s/2}}\,\dd r\\[6pt]
			&=
			\frac{\abs{S^{n-2}}}{(1+\lambda)^{(n-1)/2}\lambda^{s-n+1}}
			\int_0^{2\sqrt{1+\lambda}/\lambda}
			\frac{R^{n-2}}{(1+R^2)^{s/2}}
			\left(1-\frac{\lambda^2R^2}{4(1+\lambda)}\right)^{(n-3)/2}\dd R.
		\end{aligned}
	\end{equation}
	For $s>n-1$, define
	\[
	Z_s\coloneqq\abs{S^{n-2}}\int_0^\infty R^{n-2}(1+R^2)^{-s/2}\,\dd R<\infty.
	\]
	For the extremal $U(y,t)\coloneqq(\abs{y}^2+(1+t)^2)^{-\alpha/2}$ of \eqref{sharp-half-trace},  we have $\norm{U}_{L^q(\partial\mathbb R^n_+)}^q=Z_{n+\alpha}$, and integration by parts gives $\norm{\nabla U}_{L^p(\mathbb R^n_+)}^p=\alpha^{p-1}Z_{n+\alpha}$.
	Equality in \eqref{sharp-half-trace} then gives
	\begin{equation}\label{K-Cs}
		K^p\alpha^{p-1}=Z_{n+\alpha}^{p/q-1}.
	\end{equation}
	
	To expand the norms in \eqref{bubble-boundary-terms}--\eqref{bubble-energy-identity}, we first estimate $I_s(\lambda)$ as $\lambda\to0^+$.
	
	\begin{lemma}
		For $n\ge2$ and $s>n-1$,
		\begin{equation}\label{Cs-limit}
			(1+\lambda)^{(n-1)/2}\lambda^{s-n+1}I_s(\lambda)
			\to Z_s,\qquad\text{as }\lambda\to0^+.
		\end{equation}
		Moreover, when $s=n+\alpha$,
		\begin{equation}\label{integrated:ball-leading}
			I_{n+\alpha}(\lambda)
			=\frac{Z_{n+\alpha}+o(\lambda)}
			{(1+\lambda)^{(n-1)/2}\lambda^{\alpha+1}},
			\qquad\text{as }\lambda\to0^+.
		\end{equation}
	\end{lemma}
	
	\begin{proof}
		
		Split the first integral in \eqref{radial-integral} at $r=1$. The integral over $[1,2]$ satisfies
		\[
		\int_1^2
		\frac{r^{n-2}(1-r^2/4)^{(n-3)/2}}
		{(\lambda^2+(1+\lambda)r^2)^{s/2}}\,\dd r
		\le C\int_1^2(1-r^2/4)^{(n-3)/2}\,\dd r\le C.
		\]
		After multiplication by $(1+\lambda)^{(n-1)/2}\lambda^{s-n+1}$, the integral over $[1,2]$ tends to zero since $s>n-1$.
		For the integral over $[0,1]$, write $r=\lambda R/\sqrt{1+\lambda}$.
		The resulting integrand in \eqref{radial-integral} is bounded by
		$CR^{n-2}(1+R^2)^{-s/2}\in L^1(0,\infty)$.
		By  Lebesgue's dominated convergence theorem, \eqref{Cs-limit} holds.
		
		For $s=n+\alpha$, the mean value theorem gives
		\[
		\abs{\left(1-\frac{\lambda^2R^2}{4(1+\lambda)}\right)^{(n-3)/2}-1}
		\le C\lambda^2R^2,
		\qquad 0\le R\le\frac{\sqrt{1+\lambda}}{\lambda}.
		\]
		It follows that
		\[
		\begin{aligned}
			&\abs{(1+\lambda)^{(n-1)/2}\lambda^{\alpha+1}I_{n+\alpha}(\lambda)-Z_{n+\alpha}}\\
			&\qquad\le C\lambda^2\int_0^{\sqrt{1+\lambda}/\lambda}
			R^n(1+R^2)^{-(n+\alpha)/2}\,\dd R+C\lambda^{\alpha+1}\\[2pt]
			&\qquad\le C\begin{cases}
				\begin{aligned}
					&\lambda^2, && \alpha>1,\\[2pt]
					&\lambda^2\ln(1/\lambda), && \alpha=1,\\[2pt]
					&\lambda^{\alpha+1}, && 0<\alpha<1.
				\end{aligned}
			\end{cases}
		\end{aligned}
		\]
		This proves \eqref{integrated:ball-leading}.
	\end{proof}
	
	Using these asymptotics, we compute the leading term of $\norm{u_\lambda}_{L^q(\partial B)}^p-K^p\norm{\nabla u_\lambda}_{L^p(B)}^p$.
	
	\begin{lemma}
		Let $n\ge2$ and $1<p<n$. There exists $c_{n,p}>0$ such that
		\begin{equation}\label{integrated:ball-all-deficits}
			\norm{u_\lambda}_{L^q(\partial B)}^p
			-K^p\norm{\nabla u_\lambda}_{L^p(B)}^p
			=\begin{cases}
				\begin{aligned}
					&c_{n,p}\lambda+o(\lambda), && 1<p<\dfrac{n+1}{2},\\[2pt]
					&c_{n,p}\lambda\ln(1/\lambda)+O(\lambda), && p=\dfrac{n+1}{2},\\[2pt]
					&c_{n,p}\lambda^\alpha+o(\lambda^\alpha), && \dfrac{n+1}{2}<p<n,
				\end{aligned}
			\end{cases}
		\end{equation}
		as $\lambda\to0^+$.
		
	\end{lemma}
	\begin{proof}
		
		By \eqref{bubble-boundary-terms}--\eqref{bubble-energy-identity}, \eqref{K-Cs}, and~\eqref{integrated:ball-leading},
		\[
		\norm{u_\lambda}_{L^q(\partial B)}^p
		=Z_{n+\alpha}^{p/q}(1+\lambda)^{-(n-p)/2}+o(\lambda),
		\]
		and
		\[
		\begin{aligned}
			K^p\norm{\nabla u_\lambda}_{L^p(B)}^p
			=Z_{n+\alpha}^{p/q}\left(1+\frac\lambda2\right)(1+\lambda)^{-(n-1)/2}-\frac{K^p\alpha^{p-1}}2\lambda^\alpha I_{n+\alpha-2}(\lambda)+o(\lambda).
		\end{aligned}
		\]
		Thus,
		\[
		\norm{u_\lambda}_{L^q(\partial B)}^p -K^p\norm{\nabla u_\lambda}_{L^p(B)}^p
		= \frac{p-2}{2}Z_{n+\alpha}^{p/q}\lambda
		+\frac{K^p\alpha^{p-1}}2\lambda^\alpha I_{n+\alpha-2}(\lambda)+o(\lambda),
		\]
		and it remains to estimate $\lambda^\alpha I_{n+\alpha-2}(\lambda)$.
		
		\smallskip\noindent
		\textbf{Case~1.} \textit{$\alpha>1$, equivalently $1<p<\frac{n+1}{2}$.}
		By \eqref{Cs-limit}, $\lambda^{\alpha-1}I_{n+\alpha-2}(\lambda)\to Z_{n+\alpha-2}$. An integration by parts gives
		\[
		Z_{n+\alpha-2}=\frac{n+\alpha-2}{\alpha-1}Z_{n+\alpha}.
		\]
		Together with \eqref{K-Cs}, this gives the first case of \eqref{integrated:ball-all-deficits}, since $\frac12\bigl(p-2+\frac{n+\alpha-2}{\alpha-1}\bigr)=\frac{(p-1)(n-p)}{n+1-2p}>0$.
		
		\smallskip\noindent
		\textbf{Case~2.} \textit{$\alpha=1$, equivalently $p=\frac{n+1}{2}$.}
		In \eqref{radial-integral} with $s=n-1$, the integrals over $[0,\lambda]$ and $[1,2]$ are $O(1)$.
		On $[\lambda,1]$, we have
		\[
		\begin{aligned}
			\int_\lambda^1\abs{
				\frac{r^{n-2}(1-r^2/4)^{(n-3)/2}}
				{(\lambda^2+(1+\lambda)r^2)^{(n-1)/2}}-\frac1r
			}\,\dd r
			\le C\int_\lambda^1\left(r+\frac{\lambda}{r}+\frac{\lambda^2}{r^3}\right)\dd r\le C.
		\end{aligned}
		\]
		Thus
		$I_{n-1}(\lambda)=\abs{S^{n-2}}\ln(1/\lambda)+O(1)$,
		which gives the second case of \eqref{integrated:ball-all-deficits}.
		
		\smallskip\noindent
		\textbf{Case~3.} \textit{$0<\alpha<1$, equivalently $\frac{n+1}{2}<p<n$.}
		Since $n+\alpha-2<n-1$, we have $\abs{x-e_n}^{-(n+\alpha-2)}\in L^1(\partial B)$.
		By  Lebesgue's dominated convergence theorem, we have
		\[
		I_{n+\alpha-2}(\lambda)\to\int_{\partial B}\abs{x-e_n}^{-(n+\alpha-2)}\,\dd\sigma\in(0,\infty),
		\]
		which gives the third case of \eqref{integrated:ball-all-deficits}.
	\end{proof}
	
	For the denominator of $\mathcal Q_\theta(u_\lambda)$, we need an estimate of $\norm{u_\lambda}_{L^p(\partial B)}^p$.
	
	\begin{lemma}
		Let $n\ge2$ and $1<p<n$. There exists $C=C(n,p)>0$ such that
		\begin{equation}\label{integrated:ball-Lp}
			\norm{u_\lambda}_{L^p(\partial B)}^p\le C
			\begin{cases}
				\begin{aligned}
					&\lambda^{p-1}, && 1<p<\dfrac{1+\sqrt{4n-3}}2,\\[2pt]
					&\lambda^{p-1}\ln(1/\lambda), && p=\dfrac{1+\sqrt{4n-3}}2,\\[2pt]
					&\lambda^\alpha, && \dfrac{1+\sqrt{4n-3}}2<p<n,
				\end{aligned}
			\end{cases}
		\end{equation}
		for all $0<\lambda<1/2$.
	\end{lemma}
	\begin{proof}
		
		Taking $s=p\alpha$ in \eqref{radial-integral} and splitting at $r=\lambda$ and $r=1$, we obtain from \eqref{bubble-boundary-terms}
		\[
		\begin{aligned}
			\norm{u_\lambda}_{L^p(\partial B)}^p
			&\le C\lambda^\alpha\left(
			\lambda^{-p\alpha}\int_0^\lambda r^{n-2}\,\dd r
			+\int_\lambda^1 r^{n-2-p\alpha}\,\dd r+1\right)\\
			&\le C\left(\lambda^{p-1}
			+\lambda^\alpha\int_\lambda^1r^{p-2-\alpha}\,\dd r
			+\lambda^\alpha\right).
		\end{aligned}
		\]
		Evaluating $\int_\lambda^1r^{p-2-\alpha}\,\dd r$ gives the three cases in \eqref{integrated:ball-Lp}, with $\alpha=p-1$ equivalent to $p=(1+\sqrt{4n-3})/2$.
	\end{proof}
	
	\begin{proof}[Proof of Proposition~\ref{integrated:uncut-negative}]
		
		By \eqref{bubble-boundary-terms}, \eqref{integrated:ball-leading}, and \eqref{integrated:ball-all-deficits},
		\begin{equation}\label{integrated:bubble-limits}
			\lim_{\lambda\to0^+}\norm{u_\lambda}_{L^q(\partial B)}^p
			=\lim_{\lambda\to0^+}K^p\norm{\nabla u_\lambda}_{L^p(B)}^p
			=Z_{n+\alpha}^{p/q}>0.
		\end{equation}
		Applying the mean value theorem to $\xi\mapsto\xi^{\theta/p}$ gives, as $\lambda\to0^+$,
		
		\begin{equation}\label{necessary:original-power-transfer}
			\norm{u_\lambda}_{L^q(\partial B)}^\theta
			-K^\theta\norm{\nabla u_\lambda}_{L^p(B)}^\theta
			=\left(\frac{\theta}{p}Z_{n+\alpha}^{(\theta-p)/q}+o(1)\right)
			\Bigl(\norm{u_\lambda}_{L^q(\partial B)}^p
			-K^p\norm{\nabla u_\lambda}_{L^p(B)}^p\Bigr).
		\end{equation}
		Combining \eqref{necessary:original-power-transfer} with \eqref{integrated:ball-all-deficits}, \eqref{integrated:ball-Lp}, and \eqref{necessary:general-quotient} gives, for small $\lambda>0$,
		
		\begin{equation*}
			A\ge\mathcal Q_\theta(u_\lambda)
			\ge \frac{c\lambda^{\min\{1,\alpha\}}}
			{\bigl(\lambda^{\min\{\alpha,p-1\}}\ln(1/\lambda)\bigr)^{\theta/p}}
			=\frac{c\lambda^t}{\bigl(\ln(1/\lambda)\bigr)^{\theta/p}},
		\end{equation*}
		where $t\coloneqq\min\{1,\alpha\}-\frac{\theta}{p}\min\{\alpha,p-1\}$ and $c=c(n,p,\theta)>0$.
		Letting $\lambda\to0^+$ then yields $t\ge0$, proving \eqref{necessary:original-bound}.
		
		If $p=(n+1)/2$ and $n\ne3$, then $\alpha=1$ and $\alpha\ne p-1$. If $t=0$, then \eqref{integrated:ball-all-deficits}, \eqref{integrated:ball-Lp}, and \eqref{necessary:original-power-transfer} give $A\ge\mathcal Q_\theta(u_\lambda)\ge c\ln(1/\lambda)$, which is impossible as $\lambda\to0^+$.
		Thus $t>0$, so the inequality in \eqref{necessary:original-bound} is strict in this case.
	\end{proof}
	
	To obtain further bounds on $\theta$, we consider $u_\lambda+\tau$, where $\tau>0$ may depend on $\lambda$.
	
	\begin{proposition}\label{integrated:q-obstruction}
		Under the assumptions of Proposition~\ref{necessary:upper-bounds}, we have
		\[
		\theta\le q=\frac{p(n-1)}{n-p}.
		\]
		Furthermore, if $n=2$ and $\sqrt2<p<\frac{1+\sqrt5}{2}$, then
		\[
		\theta\le\frac1{p-1}.
		\]
	\end{proposition}
	
	\begin{proof}
		
		By \eqref{integrated:ball-all-deficits}, $\norm{u_\lambda}_{L^q(\partial B)}>K\norm{\nabla u_\lambda}_{L^p(B)}$ for all sufficiently small $\lambda>0$.
		For $0<\tau\le1$, \eqref{integrated:bubble-limits} and the mean value theorem applied to $\xi\mapsto\xi^{\theta/q}$ give
		\[
		\begin{aligned}
			\norm{u_\lambda+\tau}_{L^q(\partial B)}^\theta
			-K^\theta\norm{\nabla(u_\lambda+\tau)}_{L^p(B)}^\theta
			&\ge \norm{u_\lambda+\tau}_{L^q(\partial B)}^\theta
			-\norm{u_\lambda}_{L^q(\partial B)}^\theta\\
			&\ge c\Bigl(\norm{u_\lambda+\tau}_{L^q(\partial B)}^q
			-\norm{u_\lambda}_{L^q(\partial B)}^q\Bigr)\\
			&\ge c\left(\tau^q+\tau\int_{\partial B}u_\lambda^{q-1}\,\dd\sigma\right).
		\end{aligned}
		\]
		The last inequality uses $(a+\tau)^q-a^q\ge\frac12(\tau^q+\tau a^{q-1})$ for $a\ge0$.
		Therefore,
		\begin{equation}\label{necessary:constant-shift}
			A\ge\mathcal Q_\theta(u_\lambda+\tau)
			\ge \frac{c\left(\tau^q+\tau\int_{\partial B}u_\lambda^{q-1}\,\dd\sigma\right)}
			{\norm{u_\lambda}_{L^p(\partial B)}^\theta+\tau^\theta}.
		\end{equation}
		Fix $0<\tau\le1$. Since $\norm{u_\lambda}_{L^p(\partial B)}\to0$ by \eqref{integrated:ball-Lp}, letting $\lambda\to0^+$ in \eqref{necessary:constant-shift} gives $A\ge c\tau^{q-\theta}$.
		Letting $\tau\to0^+$ then yields $\theta\le q$.
		
		Now suppose $n=2$ and $\sqrt2<p<\frac{1+\sqrt5}{2}$, so that $\alpha>p-1$.
		Set $\tau_\lambda\coloneqq\lambda^{(p-1)/p}$.
		By \eqref{integrated:ball-Lp}, $\norm{u_\lambda}_{L^p(\partial B)}^p\le C\lambda^{p-1}$.
		Since $\alpha(q-1)=n$, \eqref{Cs-limit} with $s=n$ also gives $\int_{\partial B}u_\lambda^{q-1}\,\dd\sigma\ge c\lambda^{(2-p)/p}$ for small $\lambda>0$.
		Substituting these estimates into \eqref{necessary:constant-shift} yields
		\[
		A\ge\mathcal Q_\theta(u_\lambda+\tau_\lambda)
		\ge \frac{c\lambda^{(p-1)/p}\lambda^{(2-p)/p}}{\lambda^{(p-1)\theta/p}}
		=c\lambda^{(1-(p-1)\theta)/p}.
		\]
		Letting $\lambda\to0^+$ gives $1-(p-1)\theta\ge0$, and hence $\theta\le1/(p-1)$.
	\end{proof}
	
	\medskip
	
	Finally, for $1<\alpha<p-1$, we improve the bound on $\theta$ in Proposition~\ref{integrated:uncut-negative} by using $(u_\lambda-h_\lambda)_+$ with a suitable choice of $h_\lambda>0$.
	
	\begin{proposition}\label{opt:prop:cutcounter}
		Under the assumptions of Proposition~\ref{necessary:upper-bounds},  assume further that $n\ge4$ and $\frac{1+\sqrt{4n-3}}2<p<\frac{n+1}{2}$. Then
		\[
		\theta\le\frac{p(n-p)}{p(n-p)-(p-1)^2}.
		\]
	\end{proposition}
	
	\begin{proof}
		The assumptions give $1<\alpha<p-1$. For $0<\varepsilon<1$ to be fixed below and $0<\lambda<1/2$, set
		\[
		h_\lambda\coloneqq\varepsilon\lambda u_\lambda(e_n)
		=\varepsilon\lambda^{1-(n-p)/p}
		\quad\text{and}\quad
		w_\lambda\coloneqq(u_\lambda-h_\lambda)_+\in W^{1,p}(B).
		\]
		Then $w_\lambda(x)>0$ if and only if $\abs{x-a_\lambda}<\rho_\lambda\coloneqq\varepsilon^{-1/\alpha}\lambda^{(\alpha-1)/\alpha}$.
		Since $\alpha>1$, we have $\rho_\lambda\to0$ and $\rho_\lambda/\lambda\to\infty$ as $\lambda\to0^+$.
		
		Since $\alpha(q-1)=n$, the inequality $0\le a^q-(a-h)_+^q\le qha^{q-1}$ for $a,h\ge0$ and \eqref{Cs-limit} with $s=n$ give
		\[
		0\le\norm{u_\lambda}_{L^q(\partial B)}^q-\norm{w_\lambda}_{L^q(\partial B)}^q
		\le qh_\lambda\int_{\partial B}u_\lambda^{q-1}\,\dd\sigma
		\le C\varepsilon\lambda.
		\]
		By \eqref{integrated:bubble-limits}, both $\norm{u_\lambda}_{L^q(\partial B)}^q$ and $\norm{w_\lambda}_{L^q(\partial B)}^q$ tend to $Z_{n+\alpha}>0$ as $\lambda\to0^+$, uniformly for $0<\varepsilon<1$.
		The mean value theorem applied to $\xi\mapsto\xi^{p/q}$ therefore gives
		\[
		0\le\norm{u_\lambda}_{L^q(\partial B)}^p-\norm{w_\lambda}_{L^q(\partial B)}^p
		\le C\Bigl(\norm{u_\lambda}_{L^q(\partial B)}^q-\norm{w_\lambda}_{L^q(\partial B)}^q\Bigr)\le C\varepsilon\lambda.
		\]
		Since $\nabla w_\lambda=\nabla u_\lambda$ a.e.\ on $\{u_\lambda>h_\lambda\}$ and vanishes elsewhere, we use polar coordinates centered at $a_\lambda$ to obtain
		\[
		\begin{aligned}
			0\le\norm{\nabla u_\lambda}_{L^p(B)}^p-\norm{\nabla w_\lambda}_{L^p(B)}^p
			=\int_{B\cap\{\abs{x-a_\lambda}\ge\rho_\lambda\}}\abs{\nabla u_\lambda}^p\,\dd x
			\le C\lambda^\alpha\int_{\rho_\lambda}^\infty\rho^{-\alpha-1}\,\dd\rho
			=C\varepsilon\lambda.
		\end{aligned}
		\]
		Taking $C$ large enough for both preceding estimates, fix $0<\varepsilon<1$ such that $C\varepsilon\le c_{n,p}/4$, where $c_{n,p}$ is the constant in \eqref{integrated:ball-all-deficits}.
		By \eqref{integrated:ball-all-deficits} and $\norm{\nabla w_\lambda}_{L^p(B)}\le\norm{\nabla u_\lambda}_{L^p(B)}$, for all small $\lambda>0$,
		\begin{equation}\label{opt:eq:cutgap}
			\begin{aligned}
				\norm{w_\lambda}_{L^q(\partial B)}^p-K^p\norm{\nabla w_\lambda}_{L^p(B)}^p
				&\ge\Bigl(\norm{u_\lambda}_{L^q(\partial B)}^p-K^p\norm{\nabla u_\lambda}_{L^p(B)}^p\Bigr)\\
				&\quad-\Bigl(\norm{u_\lambda}_{L^q(\partial B)}^p-\norm{w_\lambda}_{L^q(\partial B)}^p\Bigr)\\
				&\ge\bigl(c_{n,p}-C\varepsilon+o(1)\bigr)\lambda
				\ge\frac{c_{n,p}}2\lambda.
			\end{aligned}
		\end{equation}
		
		On $\partial B\cap\{w_\lambda>0\}$, we have $r=\abs{x-e_n}<\abs{x-a_\lambda}<\rho_\lambda$.
		Using $0\le w_\lambda\le u_\lambda$ and splitting the integral in \eqref{radial-integral} at $r=\lambda$, we obtain
		\begin{equation}\label{opt:eq:cutLpoptimized}
			\begin{aligned}
				\norm{w_\lambda}_{L^p(\partial B)}^p
				&\le C\lambda^\alpha\int_0^{\rho_\lambda}
				\frac{r^{n-2}}{(\lambda^2+r^2)^{p\alpha/2}}\,\dd r\\
				&\le C\lambda^\alpha\left(\lambda^{-p\alpha}\int_0^\lambda r^{n-2}\,\dd r
				+\int_\lambda^{\rho_\lambda}r^{p-2-\alpha}\,\dd r\right)\\
				&\le C\lambda^\alpha\rho_\lambda^{p-1-\alpha}
				=C_\varepsilon\lambda^{p-(p-1)/\alpha}.
			\end{aligned}
		\end{equation}
		Here we used $\alpha<p-1$ and $\rho_\lambda>\lambda$ for small $\lambda>0$.
		By \eqref{integrated:bubble-limits} and the preceding estimates,
		\[
		\lim_{\lambda\to0^+}\norm{w_\lambda}_{L^q(\partial B)}^p
		=\lim_{\lambda\to0^+}K^p\norm{\nabla w_\lambda}_{L^p(B)}^p
		=Z_{n+\alpha}^{p/q}>0.
		\]
		The mean value theorem applied to $\xi\mapsto\xi^{\theta/p}$ and \eqref{opt:eq:cutgap} then yield
		\[
		\begin{aligned}
			\norm{w_\lambda}_{L^q(\partial B)}^\theta-K^\theta\norm{\nabla w_\lambda}_{L^p(B)}^\theta
			\ge c\Bigl(\norm{w_\lambda}_{L^q(\partial B)}^p-K^p\norm{\nabla w_\lambda}_{L^p(B)}^p\Bigr)\ge c\lambda.
		\end{aligned}
		\]
		Combining this with \eqref{necessary:general-quotient} and \eqref{opt:eq:cutLpoptimized}, we obtain
		\[
		A\ge\mathcal Q_\theta(w_\lambda)
		\ge\frac{c\lambda}{\lambda^{\frac\theta p\left(p-\frac{p-1}{\alpha}\right)}}
		=c\lambda^{1-\frac\theta p\left(p-\frac{p-1}{\alpha}\right)}.
		\]
		Letting $\lambda\to0^+$ gives $1-\frac\theta p\bigl(p-\frac{p-1}{\alpha}\bigr)\ge0$, and hence
		$ \theta\le\frac{p\alpha}{p\alpha-(p-1)}
		=\frac{p(n-p)}{p(n-p)-(p-1)^2}$.
	\end{proof}
	
	We now combine Propositions~\ref{integrated:uncut-negative}, \ref{integrated:q-obstruction}, and~\ref{opt:prop:cutcounter} to prove Proposition~\ref{necessary:upper-bounds}.
	
	\begin{proof}[Proof of Proposition~\ref{necessary:upper-bounds}]
		For $n\ge2$, direct algebra gives
		\begin{equation}\label{v6:parameter-conversion}
			\begin{aligned}
				q\le\frac p{p-1}
				&\quad\text{if and only if}\quad p\le2-\frac1n,\\
				\alpha\ge p-1
				&\quad\text{if and only if}\quad p\le\frac{1+\sqrt{4n-3}}2,\\
				\alpha\ge1
				&\quad\text{if and only if}\quad p\le\frac{n+1}{2}.
			\end{aligned}
		\end{equation}
		When $n\ge3$, since $\frac{1+\sqrt{4n-3}}{2}\le\frac{n+1}{2}$, combining Propositions~\ref{integrated:uncut-negative}--\ref{opt:prop:cutcounter} across the ranges of $\alpha$ yields
		
		\begin{equation*}
			\begin{aligned}
				\theta&\le\min\left\{q,\frac{p}{p-1}\right\},
				&&\text{for }\alpha\ge p-1,\\
				\theta&\le\frac{p(n-p)}{p(n-p)-(p-1)^2},
				&&\text{for }1<\alpha<p-1,\\
				\theta&<p,\quad\text{when }n\ge4,\qquad \theta\le2,\quad\text{when }n=3,
				&&\text{for }\alpha=1,\\
				\theta&\le p,
				&&\text{for }0<\alpha<1.
			\end{aligned}
		\end{equation*}
		Translating these ranges of $\alpha$ into intervals of $p$ using \eqref{v6:parameter-conversion} gives the bounds in all four cases of \eqref{integrated:classification-high} and excludes the endpoint $\theta=p$ when $n\ge4$ and $p=(n+1)/2$.
		
		When $n=2$,
		\begin{equation}\label{v6:plane-conversion}
			q\le\frac1{p-1}\quad\text{if and only if}\quad p\le\sqrt2,\qquad
			\alpha>p-1\quad\text{if and only if}\quad p<\frac{1+\sqrt5}{2}.
		\end{equation}
		For $1<p\le\sqrt2$, Proposition~\ref{integrated:q-obstruction} gives $\theta\le q$; for $\sqrt2<p<\frac{1+\sqrt5}{2}$, it gives $\theta\le1/(p-1)$.
		These bounds agree with \eqref{integrated:classification-plane} by \eqref{v6:plane-conversion}. On $\frac{1+\sqrt5}{2}\le p<2$, we have $0<\alpha\le p-1<1$, so
		Proposition~\ref{integrated:uncut-negative} gives $\theta\le p$.
		This gives the third case of \eqref{integrated:classification-plane}.
	\end{proof}
	
	\section{Blow-up analysis}\label{review:sec:positive}
	Fix a manifold $(\mathcal M,g)$.
	Assuming that \eqref{integrated:Ptheta} fails at a power $p\le\theta\le q$, we construct minimizers and identify their half-space blow-up profile.
	We then derive the pointwise and boundary norm estimates needed in Section~\ref{integrated:completion} to prove the sufficient conditions in Theorem~\ref{integrated:main}.
	
	\subsection{Minimizers and boundary concentration}
	For $j\ge1$ and $p\le\theta\le q$, set
	\begin{equation}\label{super:eq:min}
		\mu_{j,\theta}\coloneqq
		\inf_{\substack{u\in W^{1,p}(\mathcal{M})\\
				\norm{u}_{L^q(\partial \mathcal{M})}=1}}
		\Bigl(K^\theta\norm{\nabla_g u}_{L^p(\mathcal{M})}^\theta
		+j\norm{u}_{L^p(\partial \mathcal{M})}^\theta\Bigr).
	\end{equation}
	If \eqref{integrated:Ptheta} fails at $p\le\theta\le q$,
	then $\mu_{j,\theta}<1$ for every $j$.
	Under this assumption, we construct positive minimizers and obtain pointwise bounds describing their concentration at the boundary as $j\to\infty$.
	
	\begin{proposition}\label{manifold:minimizers}
		Fix $p\le\theta\le q$ and suppose that $\mu_{j,\theta}<1$ for all $j\ge1$.
		Then for $j$ sufficiently large, \eqref{super:eq:min} admits a positive
		H\"older continuous minimizer $u_j\in W^{1,p}(\mathcal{M})$ satisfying
		\begin{equation}\label{review:sequence-robin-equation}
			\begin{cases}
				\begin{aligned}
					-\Delta_{p,g}u_j&=0, && \text{in }\mathcal{M},\\[2pt]
					c_j\abs{\nabla_g u_j}_g^{p-2}\partial_\nu u_j
					+j\norm{u_j}_{L^p(\partial \mathcal{M})}^{\theta-p}u_j^{p-1}
					&=\mu_{j,\theta}u_j^{q-1}, && \text{on }\partial \mathcal{M},
				\end{aligned}
			\end{cases}
		\end{equation}
		and
		\begin{equation}\label{revision:principal-coefficient}
			K\norm{\nabla_g u_j}_{L^p(\mathcal{M})}\to1,\qquad\text{as }j\to\infty,
		\end{equation}
		where  $c_j\coloneqq K^\theta\norm{\nabla_gu_j}_{L^p(\mathcal{M})}^{\theta-p}$.
		Moreover, there exist points $P_j\in\partial\mathcal M$ such that
		$u_j(P_j)=\max_{\mathcal M}u_j$. Setting
		$\lambda_j\coloneqq u_j(P_j)^{-p/(n-p)}$, we have
		\begin{equation}\label{review:core-mass-lower}
			\norm{u_j}_{L^p(\partial \mathcal{M})}^p\ge\lambda_j^{p-1},\quad\text{for all $j$ sufficiently large},
		\end{equation}
		and
		\begin{equation}\label{review:original-core-penalty}
			\lambda_j\to0^+,\qquad
			j\norm{u_j}_{L^p(\partial \mathcal{M})}^{\theta-p}\lambda_j^{p-1}\to0, \qquad\text{as }j\to\infty.
		\end{equation}
	\end{proposition}
	
	\begin{remark}
		Let $\Phi_{P_j}$ be the Fermi parametrization centered at $P_j$. Along a subsequence,
		\[
		\frac{u_j\bigl(\Phi_{P_j}(\lambda_j z)\bigr)}{u_j(P_j)}
		\to U(z)
		\]
		locally uniformly on $\overline{\mathbb R^n_+}$, where $U$ is a positive extremal
		for \eqref{sharp-half-trace} with $\norm{U}_{L^q(\partial\mathbb R^n_+)}=1$.
		See the proof of Proposition~\ref{manifold:concentration}.
	\end{remark}
	
	\begin{proof}[Proof of Proposition~\ref{manifold:minimizers}]
		Fix $j$ with $\mu_{j,\theta}<1$, and let $\seq{w_k}$ be a
		minimizing sequence with $\norm{w_k}_{L^q(\partial \mathcal{M})}=1$.
		Replacing $w_k$ by $\abs{w_k}$, we may assume that $w_k\ge0$.
		By \eqref{v10:general-boundary-poincare}, $\seq{w_k}$ is bounded in
		$W^{1,p}(\mathcal{M})$. By compactness, after passing to a subsequence,
		\[
		\begin{aligned}
			w_k&\rightharpoonup w,\quad\text{in }W^{1,p}(\mathcal{M}),\\
			w_k&\to w,\quad\text{in }L^p(\mathcal{M}),\\
			w_k&\to w,\quad\text{in }L^p(\partial \mathcal{M})
			\text{ and a.e. on }\partial \mathcal{M}, \quad\text{as }k\to\infty.
		\end{aligned}
		\]
		Fatou's lemma gives $\norm{w}_{L^q(\partial \mathcal{M})}\le1$.
		Since
		\[
		K^\theta\norm{\nabla_g w}_{L^p(\mathcal{M})}^\theta
		+j\norm{w}_{L^p(\partial \mathcal{M})}^\theta
		\ge\mu_{j,\theta}\norm{w}_{L^q(\partial \mathcal{M})}^\theta,
		\]
		Lemma~\ref{review:lem:trace-energy-defect} and the inequality
		$(a+b)^{\theta/p}\ge a^{\theta/p}+b^{\theta/p}$ for $a,b\ge0$ give
		\[
		\begin{aligned}
			\mu_{j,\theta}
			&=K^\theta\lim_{k\to\infty}\norm{\nabla_g w_k}_{L^p(\mathcal{M})}^\theta
			+j\norm{w}_{L^p(\partial \mathcal{M})}^\theta\\
			&\ge K^\theta\norm{\nabla_g w}_{L^p(\mathcal{M})}^\theta +j\norm{w}_{L^p(\partial \mathcal{M})}^\theta + \left(1-\norm{w}_{L^q(\partial \mathcal{M})}^q\right)^{\theta/q}\\
			&\ge \mu_{j,\theta}\norm{w}_{L^q(\partial \mathcal{M})}^\theta +\left(1-\norm{w}_{L^q(\partial \mathcal{M})}^q\right)^{\theta/q}\\
			&\ge \mu_{j,\theta} +(1-\mu_{j,\theta}) \left(1-\norm{w}_{L^q(\partial \mathcal{M})}^q\right),
		\end{aligned}
		\]
		where the last inequality follows from $\theta\le q$ and
		$\norm{w}_{L^q(\partial \mathcal{M})}\le1$.
		Since $\mu_{j,\theta}<1$, we obtain $\norm{w}_{L^q(\partial \mathcal{M})}=1$.
		The preceding inequalities then show that $w$ is a minimizer.
		
		Set $u_j\coloneqq w$, so that
		\begin{equation}\label{review:positive-normalization}
			\norm{u_j}_{L^q(\partial \mathcal{M})}=1,\qquad
			K^\theta\norm{\nabla_gu_j}_{L^p(\mathcal{M})}^\theta
			+j\norm{u_j}_{L^p(\partial \mathcal{M})}^\theta=\mu_{j,\theta}<1.
		\end{equation}
		Taking the first variation at $u_j$ yields
		\eqref{review:sequence-robin-equation} in the weak sense.
		
		By \eqref{review:positive-normalization},
		$\norm{u_j}_{L^p(\partial \mathcal{M})}\le j^{-1/\theta}$ and
		$K\norm{\nabla_gu_j}_{L^p(\mathcal{M})}\le1$.
		By \eqref{intro:epsilon}, for every $\varepsilon>0$,
		\[\liminf_{j\to\infty}\norm{\nabla_gu_j}_{L^p(\mathcal{M})}^p\ge(K^p+\varepsilon)^{-1}.\]
		Letting $\varepsilon\to0$ gives \eqref{revision:principal-coefficient},
		and \eqref{review:positive-normalization} then yields
		$j\norm{u_j}_{L^p(\partial\mathcal M)}^\theta\to0$.
		
		For large $j$, applying Lemma~\ref{manifold:interior-estimates}(i) and
		Lemma~\ref{positive-small-mass-proposition} with $K_0=2^{-1/p}K$
		on sufficiently small neighborhoods and using a finite covering gives
		$\norm{u_j}_{L^\infty(\mathcal{M})}<\infty$.
		Lemmas~\ref{manifold:interior-estimates} and
		\ref{manifold:boundary-estimates} then yield $u_j\in C^{0,\gamma}(\mathcal{M})$
		and $u_j>0$ on $\mathcal{M}$.
		
		Testing \eqref{review:sequence-robin-equation} with
		$(u_j-\max_{\partial \mathcal{M}}u_j)_+$ shows that the maximum of $u_j$ on
		$\mathcal{M}$ is attained on $\partial \mathcal{M}$. Choose
		$P_j\in\partial \mathcal{M}$ such that
		$u_j(P_j)=\norm{u_j}_{L^\infty(\mathcal{M})}$.
		Since $q-p=p(p-1)/(n-p)$ and $\norm{u_j}_{L^q(\partial \mathcal{M})}=1$, we have
		\[
		\lambda_j^{p-1}
		=u_j(P_j)^{p-q}\int_{\partial\mathcal M}u_j^q\,\dd\sigma_g
		\le \norm{u_j}_{L^p(\partial\mathcal M)}^p.
		\]
		Thus \eqref{review:core-mass-lower} holds. Since $\norm{u_j}_{L^p(\partial\mathcal M)}\to0$, we have
		$\lambda_j\to0$ and
		\[
		j\norm{u_j}_{L^p(\partial\mathcal M)}^{\theta-p}\lambda_j^{p-1}
		\le j\norm{u_j}_{L^p(\partial\mathcal M)}^\theta\to0.
		\]
		This proves \eqref{review:original-core-penalty}.
	\end{proof}
	
	\begin{proposition}\label{manifold:concentration}
		Let $(u_j,P_j,\lambda_j)$ be as in Proposition~\ref{manifold:minimizers}.
		After passing to a subsequence such that $P_j\to P\in\partial\mathcal M$,
		for every $R>0$, there exists $c_R=c_R(n,p)>0$, such that for all sufficiently large $j$,
		\begin{equation}\label{review:sequence-core-upper}
			u_j(Q)\ge c_R u_j(P_j),\quad \forall Q\in\overline{\mathcal B_{R\lambda_j}(P_j)}.
		\end{equation}
		Moreover, for every $\varepsilon>0$, there exists $R_\varepsilon=R_\varepsilon(\mathcal M,g,p)>1$, such that for all sufficiently large $j$,
		\begin{equation}\label{review:sequence-weak-decay}
			u_j(Q)\le\varepsilon d_g(P_j,Q)^{-(n-p)/p},
			\qquad \forall Q\in\mathcal M\setminus\overline{\mathcal B_{R_\varepsilon\lambda_j}(P_j)}.
		\end{equation}
	\end{proposition}
	
	\begin{remark}
		Taking $\varepsilon=1$ in \eqref{review:sequence-weak-decay} and using
		$u_j\le u_j(P_j)=\lambda_j^{-(n-p)/p}$ on $\overline{\mathcal B_{R_1\lambda_j}(P_j)}$,
		we obtain, for all sufficiently large $j$,
		\begin{equation}\label{v13:global-boundary-potential}
			u_j(Q)^{q-p}\le C\bigl(\lambda_j+d_g(P_j,Q)\bigr)^{-(p-1)},
			\quad \forall Q\in\mathcal M,
		\end{equation}
		where $C=C(\mathcal M,g,p)>0$.
		Here we used $(q-p)(n-p)/p=p-1$.
	\end{remark}
	
	\begin{proof}[Proof of Proposition~\ref{manifold:concentration}]
		After passing to a subsequence, assume that $P_j\to P\in\partial\mathcal M$.
		Choose a smooth local orthonormal frame on $\partial\mathcal M$ near $P$ and let
		$\Phi_j\coloneqq \Phi_{P_j}$ be the associated Fermi parametrization at $P_j$.
		With $r_*$ as in Lemma~\ref{manifold:fermi-structure}, define
		\[
		h_j\coloneqq\Phi_j^*g,\quad
		\widetilde h_j(z)\coloneqq h_j(\lambda_j z),
		\quad\text{and}\quad
		v_j(z)\coloneqq\frac{u_j\bigl(\Phi_j(\lambda_j z)\bigr)}{u_j(P_j)}.
		\]
		Rescaling \eqref{review:sequence-robin-equation} gives
		\begin{equation}\label{review:rescaled-boundary-flux}
			\begin{cases}
				\begin{aligned}
					-\Delta_{p,\widetilde h_j}v_j&=0, && \text{in }B_{r_*/\lambda_j}^+,\\[2pt]
					\abs{\nabla_{\widetilde h_j}v_j}_{\widetilde h_j}^{p-2}\partial_\nu v_j&=f_j, && \text{on }\partial'B_{r_*/\lambda_j}^+,
				\end{aligned}
			\end{cases}
		\end{equation}
		where
		\[
		f_j\coloneqq c_j^{-1}\Bigl(\mu_{j,\theta}v_j^{q-1}
		-j\norm{u_j}_{L^p(\partial \mathcal{M})}^{\theta-p}
		\lambda_j^{p-1}v_j^{p-1}\Bigr).
		\]
		Fix $R>0$. Since $0<v_j\le v_j(0)=1$ and $\mu_{j,\theta}<1$, it follows from
		\eqref{revision:principal-coefficient} and \eqref{review:original-core-penalty} that
		\begin{equation*}
			\norm{f_j}_{L^\infty(\partial'B_{2R}^+)}\le C,\qquad\text{for all sufficiently large $j$.}
		\end{equation*}
		By Lemmas~\ref{manifold:interior-estimates}(i) and~\ref{manifold:boundary-estimates}(i),
		\[\norm{v_j}_{C^{0,\gamma}(\overline{B_R^+})}\le C_R.\]
		Here $\gamma$ and $C_R$ are independent of $j$ since $\widetilde h_j\to I$ in
		$C^1(\overline{B_{2R}^+})$ by Lemma~\ref{manifold:fermi-structure}.
		
		By \eqref{super:eq:min} and the boundary Poincar\'e inequality, $\norm{u_j}_{W^{1,p}(\mathcal M)}\le C$.
		The Sobolev inequality and Lemma~\ref{manifold:fermi-structure} then give
		\begin{equation}\label{review:rescaled-energy-bound}
			\norm{\nabla v_j}_{L^p(B_R^+)}+\norm{v_j}_{L^{p^*}(B_R^+)}\le C,\quad \text{for all $R>0$ with $R\lambda_j\le r_*$},
		\end{equation}
		where $C$ is independent of $R$ and $j$.
		Passing to a diagonal subsequence, we obtain
		\begin{equation}\label{review:rescaled-weak-convergence}
			\begin{aligned}
				v_j\rightharpoonup U,\quad\text{ in }W^{1,p}(B_R^+),\qquad
				v_j\to U,\quad\text{ in }C^0(\overline{B_R^+}),
			\end{aligned}
		\end{equation}
		for every $R>0$, with $U(0)=1$.
		
		Fix $R>0$ and take $0\le\eta\in C_c^\infty(B_{2R})$ with $\eta=1$ on $B_R$.
		Testing \eqref{review:rescaled-boundary-flux} with $\eta(v_j-U)$ and using the bound on $f_j$ and \eqref{review:rescaled-energy-bound}--\eqref{review:rescaled-weak-convergence}, we obtain
		\[
		\int_{B_{2R}^+}\eta
		\bigl(\abs{\nabla v_j}^{p-2}\nabla v_j-\abs{\nabla U}^{p-2}\nabla U\bigr)
		\cdot(\nabla v_j-\nabla U)\,\dd z\to0.
		\]
		The standard monotonicity inequalities and, for $1<p<2$, H\"older's inequality give
		\begin{equation}\label{review:positive-rescaled-convergence}
			\nabla v_j\to \nabla U,\quad\text{in }L^p(B_R^+).
		\end{equation}
		
		By \eqref{super:eq:min} and \eqref{revision:principal-coefficient},
		$\mu_{j,\theta}\to1$ and $c_j\to K^p$. Hence \eqref{review:original-core-penalty} and
		\eqref{review:rescaled-weak-convergence} give
		\[
		f_j\to K^{-p}U^{q-1},\quad\text{locally uniformly on }\partial\mathbb R^n_+.
		\]
		By \eqref{review:rescaled-energy-bound}--\eqref{review:rescaled-weak-convergence} and $\norm{u_j}_{L^q(\partial\mathcal M)}=1$,
		$U\in\dot{W}^{1,p}(\mathbb R^n_+)$ and $\norm{U}_{L^q(\partial\mathbb R^n_+)}\le1$.
		Sending $j\to\infty$ in \eqref{review:rescaled-boundary-flux}, we use
		\eqref{review:positive-rescaled-convergence} to obtain
		\[
		\begin{cases}
			\begin{aligned}
				-\Delta_pU&=0, && \text{in }\mathbb R^n_+,\\
				K^p\abs{\nabla U}^{p-2}\partial_\nu U&=U^{q-1}, && \text{on }\partial\mathbb R^n_+.
			\end{aligned}
		\end{cases}
		\]
		Testing with $U$, we use $U(0)=1$ and \eqref{sharp-half-trace} to obtain
		\[
		0<\norm{U}_{L^q(\partial\mathbb R^n_+)}^p
		\le K^p\norm{\nabla U}_{L^p(\mathbb R^n_+)}^p
		=\norm{U}_{L^q(\partial\mathbb R^n_+)}^q\le1.
		\]
		Since $p<q$, $\norm{U}_{L^q(\partial\mathbb R^n_+)}=1$ and $U$ is an extremal for \eqref{sharp-half-trace}. Since $U(0)=\max U=1$,
		by \cite[(1.6)--(1.7)]{MN}, $U>0$ is uniquely determined by $n$ and $p$.
		
		Fix $R>0$ and set $c_R\coloneqq \tfrac12\min_{\overline{B_{2R}^+}}U>0$.
		By \eqref{review:rescaled-weak-convergence}, $v_j\ge c_R$ on $\overline{B_{2R}^+}$ for large $j$.
		Since $\overline{\mathcal B_{R\lambda_j}(P_j)}\subset\Phi_j(\lambda_j\overline{B_{2R}^+})$, \eqref{review:sequence-core-upper} follows.
		
		It remains to prove \eqref{review:sequence-weak-decay}.
		Fix $\varepsilon>0$ and let $\delta>0$ be chosen below.
		Since $U\in\dot W^{1,p}(\mathbb R^n_+)$, we may choose $R>1$ such that
		\[
		\norm{\nabla U}_{L^p(\mathbb R^n_+\setminus B_R^+)}
		+\norm{U}_{L^{p^*}(\mathbb R^n_+\setminus B_R^+)}\le\delta.
		\]
		For this fixed $R$, \eqref{review:positive-rescaled-convergence} gives
		\[
		\int_{\Phi_j(B_{R\lambda_j}^+)}\abs{\nabla_g u_j}_g^p\,\dd v_g
		=\int_{B_R^+}\abs{\nabla_{\widetilde h_j}v_j}_{\widetilde h_j}^p\,\dd v_{\widetilde h_j}
		\to\int_{B_R^+}\abs{\nabla U}^p\,\dd z.
		\]
		Together with \eqref{revision:principal-coefficient} and
		$\norm{\nabla U}_{L^p(\mathbb R^n_+)}^p=K^{-p}$, this yields
		\[
		\norm{\nabla_g u_j}_{L^p(\mathcal M\setminus\Phi_j(B_{R\lambda_j}^+))}\le2\delta
		\]
		for all sufficiently large $j$. Choose $\eta\in C^\infty(\mathcal M)$ with $0\le\eta\le1$,
		\[
		\eta=0,\quad\text{ on }\Phi_j(\overline{B_{R\lambda_j}^+}),\quad
		\eta=1,\quad\text{ on }\mathcal M\setminus\Phi_j(\overline{B_{2R\lambda_j}^+}),\quad
		\abs{\nabla_g\eta}_g\le C/(R\lambda_j).
		\]
		By H\"older's inequality and \eqref{review:rescaled-weak-convergence}, for all sufficiently large $j$,
		\[
		\begin{aligned}
			\norm{\nabla_g(\eta u_j)}_{L^p(\mathcal M)}
			\le\norm{\nabla_g u_j}_{L^p(\mathcal M\setminus\Phi_j(B_{R\lambda_j}^+))}
			+C\norm{v_j}_{L^{p^*}(B_{2R}^+\setminus B_R^+)}\le C\delta.
		\end{aligned}
		\]
		By \eqref{super:eq:min}, $\norm{\eta u_j}_{L^p(\partial\mathcal M)}\le j^{-1/\theta}\le\delta$
		for large $j$. By \eqref{v10:general-boundary-poincare},
		$\norm{\eta u_j}_{W^{1,p}(\mathcal M)}\le C\delta$.
		By \eqref{manifold:distance-comparison}, $\eta=1$ outside
		$\mathcal B_{C_0R\lambda_j}(P_j)$ for a fixed $C_0>1$ depending only on $\mathcal M,g$.
		Thus \eqref{manifold:global-Sobolev} and \eqref{appendix:bounded-trace} give
		\[
		\norm{u_j}_{L^{p^*}(\mathcal M\setminus\mathcal B_{C_0R\lambda_j}(P_j))}
		+\norm{u_j}_{L^q(\partial\mathcal M\setminus\mathcal B_{C_0R\lambda_j}(P_j))}
		\le C\delta.
		\]
		Let $\varepsilon_0$ be as in Lemma~\ref{positive-small-mass-proposition} with $K_0=2^{-1/p}K$, and decrease $\delta$ such that $C\delta\le\min\{1,\varepsilon_0\}$.
		Since $c_j\ge K_0^p$ and $\mu_{j,\theta}<1$ for large $j$,
		\eqref{review:sequence-robin-equation} gives
		\[
		K_0^p\abs{\nabla_g u_j}_g^{p-2}\partial_\nu u_j\le u_j^{q-1},
		\quad\text{on }\partial\mathcal M.
		\]
		We apply Lemmas~\ref{positive-small-mass-proposition} and~\ref{manifold:interior-estimates}(i), after rescaling
		on balls of radius comparable to $\min\{d_g(P_j,Q),1\}$, to obtain
		\[
		d_g(P_j,Q)^{(n-p)/p}u_j(Q)
		\le C\norm{u_j}_{L^{p^*}(\mathcal M\setminus\mathcal B_{C_0R\lambda_j}(P_j))}
		\le C_1\delta,\quad\forall Q\in\mathcal M\setminus\overline{\mathcal B_{2C_0R\lambda_j}(P_j)},
		\]
		where $C_1$ depends only on $\mathcal M,g,p$.
		Decrease $\delta$  so that $C_1\delta\le\varepsilon$,
		and set $R_\varepsilon\coloneqq2C_0R$.
		This proves \eqref{review:sequence-weak-decay}.
	\end{proof}
	
	\subsection{A pointwise upper bound}
	In this subsection, we prove a pointwise upper bound when $\theta=p$, with exponent $\alpha=(n-p)/(p-1)$.
	
	\begin{proposition}\label{manifold:upper-alpha}
		Assume that $\theta=p$, and let $(u_j,P_j,\lambda_j)$ be the subsequence in
		Proposition~\ref{manifold:concentration}.
		Then for all sufficiently large $j$,
		\begin{equation}\label{manifold:global-subalpha}
			u_j(Q)\le C\lambda_j^{\alpha-(n-p)/p}
			\bigl(\lambda_j+d_g(P_j,Q)\bigr)^{-\alpha},\quad \forall Q\in\mathcal M,
		\end{equation}
		where $C=C(\mathcal M,g,p)>0$.
	\end{proposition}
	
	To prove Proposition~\ref{manifold:upper-alpha}, we compare $(u_j-M)_+$ with a barrier
	on a half-annulus around $P_j$ in Fermi coordinates, choosing $M$ so that $(u_j-M)_+$ vanishes
	on the outer hemisphere.
	
	Recall that $\Phi_j=\Phi_{P_j}$ is the Fermi parametrization at $P_j$
	and $h_j=\Phi_j^*g$.
	Let $r_*$ be as in Lemma~\ref{manifold:fermi-structure}, and set $r\coloneqq\abs{x}$
	for $x=(y,t)\in\overline{B_{r_*}^+}$.
	For $p\le\theta\le q$, $s>0$, $R>1$, and $0<\rho<r_*$ with $R\lambda_j<\rho$,
	we consider the following conditions on $W_j\in C^2(\overline{B_\rho^+}\setminus B_{R\lambda_j})$,
	for $R\lambda_j<r<\rho$:
	\begin{equation}\label{v10:common-barrier-hypotheses}
		\begin{cases}
			\begin{aligned}
				-\Delta_{p,h_j}W_j&\ge0, && t>0,\\
				\abs{\nabla_{h_j}W_j}_{h_j}^{p-2}\partial_\nu W_j
				&\ge(\beta_j\circ\Phi_j)W_j^{p-1}, && t=0,\\
				r^{-s}/2\le W_j&\le2r^{-s}, && t\ge0,
			\end{aligned}
		\end{cases}
	\end{equation}
	where $\beta_j\coloneqq2^{p-1}\mu_{j,\theta}u_j^{q-p}/c_j$ on $\partial\mathcal M$. Recall that $c_j=K^\theta\norm{\nabla_g u_j}_{L^p(\mathcal M)}^{\theta-p}\to K^p$.
	
	\begin{lemma}\label{manifold:barrier-to-decay}
		Assume that $\theta=p$, and let $(u_j,P_j,\lambda_j)$ be the subsequence in Proposition~\ref{manifold:concentration}.
		Fix $(n-p)/p<s\le\alpha$.
		Suppose there exist $R>1$ and $0<\rho<r_*/2$, such that for all sufficiently large $j$,
		there exists $W_j\in C^2(\overline{B_\rho^+}\setminus B_{R\lambda_j})$
		satisfying \eqref{v10:common-barrier-hypotheses}.
		Then, for all sufficiently large $j$,
		\begin{equation}\label{review:claim-pointwise-bound}
			u_j(Q)\le C\lambda_j^{s-(n-p)/p}
			\bigl(\lambda_j+d_g(P_j,Q)\bigr)^{-s},
			\qquad \forall Q\in\mathcal M,
		\end{equation}
		where $C=C(\mathcal M,g,p,s,R,\rho)>0$.
		
	\end{lemma}
	
	\begin{proof}
		Set
		\[
		M_{j,\rho/2}\coloneqq\max_{\Phi_j(\partial''B_{\rho/2}^+)}u_j \quad\text{and}
		\quad M_{j,\rho}\coloneqq\max_{\Phi_j(\partial''B_\rho^+)}u_j.
		\]
		Since $\theta=p$, we have $c_j=K^p$. By \eqref{review:sequence-robin-equation}
		and \eqref{review:sequence-weak-decay}, for all sufficiently large $j$,
		\[
		\abs{\nabla_g u_j}_g^{p-2}\partial_\nu u_j
		=K^{-p}\bigl(\mu_{j,p}u_j^{q-p}-j\bigr)u_j^{p-1}
		\le-u_j^{p-1},\quad \text{on }\partial\mathcal M\setminus\Phi_j(B_{\rho/2}^+\cup\partial'B_{\rho/2}^+).
		\]
		Applying Lemma~\ref{lem:boundary-potential-comparison} with
		$u=u_j$, $v=M_{j,\rho/2}$, and $\beta=-1$, we obtain
		\begin{equation}\label{review:original-exterior-maximum}
			u_j\le M_{j,\rho/2},
			\qquad\text{on }\mathcal M\setminus\Phi_j(B_{\rho/2}^+\cup\partial'B_{\rho/2}^+).
		\end{equation}
		
		For each $P\in\partial\mathcal M$, set
		\[
		\Omega_P\coloneqq\mathcal M\setminus\Phi_P(\overline{B_{2\rho/3}^+}) \quad\text{and}\quad
		E_P\coloneqq\mathcal M\setminus\Phi_P(B_{3\rho/4}^+\cup\partial'B_{3\rho/4}^+).
		\]
		Choose a neighborhood $U_P$ of $P$ in $\partial\mathcal M$, such that
		\[
		\Phi_Q(\overline{B_{\rho/2}^+})\cap\overline{\Omega_P}=\varnothing\quad\text{and}\quad \Phi_Q(\partial''B_\rho^+)\subset E_P,\qquad \forall Q\in U_P.
		\]
		Such a neighborhood exists since $\Phi_P$ depends smoothly on $P$.
		Whenever $P_j\in U_P$, Lemma~\ref{lem:robin-contraction} and
		\eqref{review:original-exterior-maximum} give, for all sufficiently large $j$,
		\[
		\begin{aligned}
			M_{j,\rho}\le\max_{E_P}u_j
			\le c_{\rho,P}\max_{\Phi_P(\partial''B_{2\rho/3}^+)}u_j
			\le c_{\rho,P}M_{j,\rho/2},
		\end{aligned}
		\]
		where $0<c_{\rho,P}<1$ depends only on $\mathcal M,g,p,\rho,P$.
		By compactness, choose $P_1,\ldots,P_N$ such that
		\[
		\partial\mathcal M=\bigcup_{\ell=1}^N U_{P_\ell},
		\qquad c_\rho\coloneqq\max_{1\le\ell\le N}c_{\rho,P_\ell}<1.
		\]
		Then $M_{j,\rho}\le c_\rho M_{j,\rho/2}$ for all sufficiently large $j$,
		with $c_\rho=c_\rho(\mathcal M,g,p)$.
		By \eqref{review:sequence-weak-decay}, $M_{j,\rho}\to0$ as $j\to\infty$.
		For all sufficiently large $j$,
		\begin{equation}\label{v10:positive-threshold}
			j\ge\mu_{j,p}(2M_{j,\rho})^{q-p}.
		\end{equation}
		Set $w_j\coloneqq(u_j-M_{j,\rho})_+$. By \eqref{review:sequence-robin-equation} and Lemma~\ref{manifold:positive-part},
		\[
		\begin{cases}
			\begin{aligned}
				-\Delta_{p,g}w_j&\le0, && \text{in }\mathcal M,\\[2pt]
				\abs{\nabla_g w_j}_g^{p-2}\partial_\nu w_j
				&\le\alpha_j u_j^{p-1}, && \text{on }\partial\mathcal M,
			\end{aligned}
		\end{cases}
		\]
		where
		\[
		\alpha_j\coloneqq\frac{\mathbf1_{\{u_j>M_{j,\rho}\}}}{K^p}
		\bigl(\mu_{j,p}u_j^{q-p}
		-j\bigr).
		\]
		By \eqref{v10:positive-threshold}, on $\partial\mathcal M$,
		\[
		\alpha_j\le
		\begin{cases}
			\begin{aligned}
				&0, && u_j\le2M_{j,\rho},\\
				&2^{1-p}\beta_j, && u_j>2M_{j,\rho}.
			\end{aligned}
		\end{cases}
		\]
		Since $u_j\le2w_j$ on $\{u_j>2M_{j,\rho}\}$, it follows that
		\[
		\alpha_j u_j^{p-1}\le\beta_jw_j^{p-1},
		\quad\text{on }\partial\mathcal M.
		\]
		
		Set $v\coloneqq2R^s\lambda_j^{s-(n-p)/p}W_j\circ\Phi_j^{-1}$.
		By \eqref{v10:common-barrier-hypotheses}, we have
		$v\ge R^s\lambda_j^{s-(n-p)/p}\rho^{-s}>0$ and
		\[
		\begin{cases}
			\begin{aligned}
				-\Delta_{p,g}v&\ge0, && \text{in }\Phi_j(B_\rho^+\setminus\overline{B_{R\lambda_j}^+}),\\[2pt]
				\abs{\nabla_g v}_g^{p-2}\partial_\nu v
				&\ge\beta_jv^{p-1}, && \text{on }\Gamma_N\coloneqq\Phi_j\bigl(\partial'B_\rho^+
				\setminus\overline{\partial'B_{R\lambda_j}^+}\bigr).
			\end{aligned}
		\end{cases}
		\]
		The choice of $M_{j,\rho}$, the bound $u_j\le u_j(P_j)$, and
		\eqref{v10:common-barrier-hypotheses} imply
		\[
		\begin{cases}
			\begin{aligned}
				w_j&=0\le v, && \text{on }\Phi_j(\partial''B_\rho^+),\\[2pt]
				w_j&\le\lambda_j^{-(n-p)/p}\le v, && \text{on }\Phi_j(\partial''B_{R\lambda_j}^+).
			\end{aligned}
		\end{cases}
		\]
		Thus $w_j\le v$ on $\Gamma_D\coloneqq\Phi_j\bigl(\partial''B_\rho^+
		\cup\partial''B_{R\lambda_j}^+\bigr)$. Applying Lemma~\ref{lem:boundary-potential-comparison} on
		$\Phi_j(B_\rho^+\setminus\overline{B_{R\lambda_j}^+})$
		with $u=w_j$, $v$ as above, and $\beta=\beta_j$ gives $w_j\le v$.
		Using $W_j\le2r^{-s}$, we obtain
		\begin{equation}
			u_j(\Phi_j(x))\le M_{j,\rho}
			+4R^s\lambda_j^{s-(n-p)/p}r^{-s},
			\qquad R\lambda_j\le r\le\rho.
		\end{equation}
		Evaluating on $\partial''B_{\rho/2}^+$ and using
		$M_{j,\rho}\le c_\rho M_{j,\rho/2}$ with $c_\rho<1$, we obtain
		\begin{equation}\label{review:claim-boundary-maxima}
			M_{j,\rho}\le M_{j,\rho/2}\le C\lambda_j^{s-(n-p)/p}.
		\end{equation}
		Combining \eqref{review:original-exterior-maximum}--\eqref{review:claim-boundary-maxima}, we use 
		$u_j\le u_j(P_j)=\lambda_j^{-(n-p)/p}$ and \eqref{manifold:distance-comparison} to obtain \eqref{review:claim-pointwise-bound}.
	\end{proof}
	
	The following lemma constructs barriers for $s<\alpha$,  which will also be used for
	$\theta>p$ in Subsection~\ref{sec4:comparison-lower}.
	
	\begin{lemma}\label{manifold:upper-barrier-construction}
		Fix $p\le\theta\le q$ and $0<s<\alpha$. Let $(u_j,P_j,\lambda_j)$ be the subsequence in
		Proposition~\ref{manifold:concentration}.
		There exist $R>1$ and $0<\rho<r_*/2$, depending only on $\mathcal M,g,p,s$, such that for all sufficiently large $j$, there exists
		$W_j\in C^2(\overline{B_\rho^+}\setminus B_{R\lambda_j})$ satisfying
		\eqref{v10:common-barrier-hypotheses}.
	\end{lemma}
	
	\begin{proof}
		For $x=(y,t)\in\overline{B_{r_*}^+}\setminus\{0\}$, define
		\[
		W(x)\coloneqq r^{-s}-btr^{-s-1},
		\qquad r=\abs{x},
		\]
		where $0<b<1/2$ is a constant to be chosen below. Clearly,
		\[
		\frac12r^{-s}\le W\le2r^{-s},
		\qquad\text{on }\overline{B_{r_*}^+}\setminus\{0\}.
		\]
		Since $\sum_{m=0}^2r^{s+m}\abs{\nabla^m(W-r^{-s})}\le Cb$,
		Lemma~\ref{manifold:radial-error}(ii) allows us to fix $b>0$ and
		$0<\rho<r_*/2$ sufficiently small such that
		\[
		\begin{aligned}
			-\Delta_{p,h_j}W
			&\ge-\Delta_pr^{-s}-C(b+r)r^{-s(p-1)-p}\\
			&=\bigl[s^{p-1}(p-1)(\alpha-s)-C(b+r)\bigr]r^{-s(p-1)-p}>0,
			\quad\text{in }B_\rho^+.
		\end{aligned}
		\]
		
		On $\partial'B_\rho^+\setminus\{0\}$, a direct computation and \eqref{manifold:metric-bounds} give
		\[
		\abs{\nabla_{h_j}W}_{h_j}^{p-2}\partial_\nu W
		\ge c_br^{1-p}W^{p-1},
		\]
		where $c_b=c_b(\mathcal M,g,p,s,b)>0$.
		Since $c_j\ge K^p/2$ for large $j$ and $(q-p)(n-p)/p=p-1$,
		\eqref{review:sequence-weak-decay} and \eqref{manifold:distance-comparison}
		allow us to choose $R=R(\mathcal M,g,p,s)>1$ such that, for all sufficiently large $j$,
		\[
		\beta_j(\Phi_j(x))
		=\frac{2^{p-1}\mu_{j,\theta}}{c_j}u_j(\Phi_j(x))^{q-p}
		\le c_br^{1-p},
		\quad\text{on }\partial'B_\rho^+\setminus\overline{\partial'B_{R\lambda_j}^+}.
		\]
		These estimates show that $W_j=W$
		satisfies \eqref{v10:common-barrier-hypotheses}.
	\end{proof}
	
	\begin{proof}[Proof of Proposition~\ref{manifold:upper-alpha}]
		By Lemma~\ref{manifold:barrier-to-decay} and Lemma~\ref{manifold:upper-barrier-construction} with $\theta=p$ and $s=(n-p)/p+\alpha/(2p)<\alpha$,  for all sufficiently large $j$,
		\[
		u_j(Q)\le C\lambda_j^{\alpha/(2p)}
		\bigl(\lambda_j+d_g(P_j,Q)\bigr)^{-(n-p)/p-\alpha/(2p)},
		\qquad \forall Q\in\mathcal M,
		\]
		where $C=C(\mathcal M,g,p)>0$.
		Using \eqref{manifold:distance-comparison} and $q-p=p/\alpha$, we obtain
		\[
		\beta_j(\Phi_j(x))
		=\frac{2^{p-1}\mu_{j,p}}{K^p}u_j(\Phi_j(x))^{q-p}
		\le C_0\lambda_j^{1/2}r^{-(p-1)-1/2}, \quad \text{on } \partial'B_{r_*}^+\setminus\{0\},
		\]
		where $C_0=C_0(\mathcal M,g,p)>0$.
		Fix $\gamma\coloneqq\frac12\min\{1,\alpha\}$.
		For $x=(y,t)\in\overline{B_{r_*}^+}\setminus\{0\}$, define
		\[
		W_j(x)\coloneqq r^{-\alpha}+r^{-\alpha+\gamma}
		-a\lambda_j^{1/2}r^{-\alpha-1/2}
		-bt\lambda_j^{1/2}r^{-\alpha-3/2},
		\qquad r=\abs{x},
		\]
		where $a,b>0$ are constants to be chosen below.
		
		For sufficiently small $0<\rho<r_*/2$ and sufficiently large $R>1$, to be determined later,
		a direct computation and \eqref{manifold:metric-bounds} give
		\[
		\abs{\nabla_{h_j}W_j}_{h_j}^{p-2}\partial_\nu W_j
		\ge cb\lambda_j^{1/2}r^{-(p-1)-1/2}W_j^{p-1},\quad\text{on } \partial'B_\rho^+\setminus\overline{\partial'B_{R\lambda_j}^+},
		\]
		where $c=c(n,p)>0$.
		Choose $b\ge C_0/c$, and the boundary inequality in \eqref{v10:common-barrier-hypotheses} follows.
		
		To satisfy $-\Delta_{p,h_j}W_j\ge0$ in $B_\rho^+\setminus\overline{B_{R\lambda_j}^+}$, set $\psi_j\coloneqq W_j-r^{-\alpha}$ and
		let $\mathscr L$ denote the linearization of $\Delta_p$ at $r^{-\alpha}$
		(see Appendix~\ref{appendix:radial-expansions}).
		By \eqref{review:original-linearization-formulas},
		\[
		\begin{aligned}
			-\mathscr{L}\psi_j
			=\alpha^{p-2}(p-1)r^{-n}
			\Bigl[\gamma(\alpha-\gamma)r^\gamma
			+\frac12(\lambda_j/r)^{1/2}
			\Bigl(a\bigl(\alpha+\tfrac12\bigr)
			-b\bigl(\alpha+\tfrac32\bigr)\frac{t}{r}\Bigr)\Bigr].
		\end{aligned}
		\]
		Choose $a>0$ so that $a\bigl(\alpha+\tfrac12\bigr)-b\bigl(\alpha+\tfrac32\bigr)\ge1$. Then
		\[ -\mathscr{L}\psi_j\ge C_1r^{-n}\bigl(r^\gamma+(\lambda_j/r)^{1/2}\bigr),\]
		where $C_1=C_1(n,p)>0$. The values of $a$ and $b$ are fixed now.
		
		For $R\lambda_j\le r\le\rho$, a direct computation gives
		\[
		\sum_{m=0}^2r^{\alpha+m}\abs{\nabla^m\psi_j}
		\le C\bigl(r^\gamma+(\lambda_j/r)^{1/2}\bigr)
		\le C_2(\rho^\gamma+R^{-1/2}),
		\]
		where $C_2=C_2(\mathcal M,g,p)>0$.
		Choose $0<\rho<r_*/2$ sufficiently small and $R>1$ sufficiently large so that
		$C_2(\rho^\gamma+R^{-1/2})\le\gamma$.
		The term $m=0$ then gives
		\[
		\frac12r^{-\alpha}\le W_j\le2r^{-\alpha}.
		\]
		Since $\gamma\le\alpha/2$, by Lemma~\ref{manifold:radial-error}(i), we have
		\[
		\abs{\Delta_{p,h_j}W_j-\mathscr{L}\psi_j}
		\le Cr^{-n}\bigl[\bigl(r^\gamma+(\lambda_j/r)^{1/2}\bigr)^2+r\bigr],
		\]
		where $C=C(\mathcal M,g,p)>0$.
		Using $r\le\rho^{1-\gamma}r^\gamma$, we obtain
		\[
		-\Delta_{p,h_j}W_j
		\ge r^{-n}\bigl(r^\gamma+(\lambda_j/r)^{1/2}\bigr)
		\Bigl[C_1-C\bigl(\rho^\gamma+R^{-1/2}+\rho^{1-\gamma}\bigr)\Bigr],
		\quad\text{in }B_\rho^+\setminus\overline{B_{R\lambda_j}^+}.
		\]
		Decreasing $\rho$ and increasing $R$ if necessary ensures
		$C(\rho^\gamma+R^{-1/2}+\rho^{1-\gamma})\le C_1$,
		and hence $-\Delta_{p,h_j}W_j\ge0$.
		Therefore, $W_j$ satisfies \eqref{v10:common-barrier-hypotheses}.
		Applying Lemma~\ref{manifold:barrier-to-decay} with $s=\alpha$ proves \eqref{manifold:global-subalpha}.
	\end{proof}
	
	\subsection{Estimates of the boundary term}\label{sec4:comparison-lower}
	
	We now derive estimates for $j\norm{u_j}_{L^p(\partial\mathcal M)}^\theta$.
	For $\delta>0$ and $0<\lambda<1/2$, set
	\begin{equation}\label{shared:H-delta}
		H_\delta(\lambda)\coloneqq
		\begin{cases}
			\begin{aligned}
				&\lambda^\delta, && 0<\delta<1,\\
				&\lambda\ln(1/\lambda), && \delta=1,\\
				&\lambda, && \delta>1.
			\end{aligned}
		\end{cases}
	\end{equation}
	
	\begin{lemma}\label{shared:geometric-comparison}
		Fix $s>(n-p)/p$ and $C_0>0$.
		Let $P_j\in\partial\mathcal M$, $\lambda_j\to0^+$, and
		$w_j\in W^{1,p}(\mathcal M)\cap C(\mathcal M)$ satisfy
		\begin{equation}\label{shared:comparison-pde}
			\begin{cases}
				\begin{aligned}
					-\Delta_{p,g}w_j&\le0,\quad w_j\ge0, && \text{in }\mathcal M,\\[2pt]
					\abs{\nabla_gw_j}_g^{p-2}\partial_\nu w_j
					&\le C_0\bigl(\lambda_j+d_g(P_j,\widecdot)\bigr)^{1-p}w_j^{p-1}, && \text{on }\partial\mathcal M,
				\end{aligned}
			\end{cases}
		\end{equation}
		and
		\begin{equation}\label{shared:comparison-decay}
			w_j(Q)\le C_0\lambda_j^{s-(n-p)/p}
			\bigl(\lambda_j+d_g(P_j,Q)\bigr)^{-s},\quad \forall Q\in\mathcal M.
		\end{equation}
		Then, for all sufficiently large $j$,
		\[
		\norm{w_j}_{L^q(\partial\mathcal M)}^p\le K^p\norm{\nabla_gw_j}_{L^p(\mathcal M)}^p+CH_\delta(\lambda_j),
		\]
		where $\delta\coloneqq ps-(n-p)>0$ and $C>0$ depends only on $\mathcal{M},g,p,s,C_0$.
	\end{lemma}
	
	\begin{proof}
		\textbf{Step~1.} \textit{Gradient estimates.}
		Write $d_j(Q)\coloneqq d_g(P_j,Q)$.
		Since $d_j$ is Lipschitz with $\abs{\nabla_gd_j}_g\le1$ a.e., testing \eqref{shared:comparison-pde}
		with $\phi\coloneqq(\lambda_j+d_j)w_j$ and applying Young's inequality gives
		\[
		\begin{aligned}
			\int_{\mathcal{M}}(\lambda_j+d_j)\abs{\nabla_gw_j}_g^p\,\dd v_g
			&\le \int_{\mathcal{M}}w_j\abs{\nabla_gw_j}_g^{p-1}\,\dd v_g
			+C_0\int_{\partial \mathcal{M}}(\lambda_j+d_j)^{2-p}w_j^p\,\dd\sigma_g
			\\
			&\le\frac12\int_{\mathcal{M}}(\lambda_j+d_j)\abs{\nabla_gw_j}_g^p\,\dd v_g
			+C\int_{\mathcal{M}}(\lambda_j+d_j)^{1-p}w_j^p\,\dd v_g\\
			&\quad+C_0\int_{\partial \mathcal{M}}(\lambda_j+d_j)^{2-p}w_j^p\,\dd\sigma_g.
		\end{aligned}
		\]
		By
		\eqref{shared:comparison-decay} and \eqref{shared:H-delta}, 
		\begin{equation}\label{v4:distance-weighted-energy}
			\begin{aligned}
				\int_{\mathcal{M}}(\lambda_j+d_j)\abs{\nabla_gw_j}_g^p\,\dd v_g
				&\le C\int_{\mathcal{M}}(\lambda_j+d_j)^{1-p}w_j^p\,\dd v_g
				+C\int_{\partial \mathcal{M}}(\lambda_j+d_j)^{2-p}w_j^p\,\dd\sigma_g\\
				&\le C\lambda_j^\delta\left(1+\int_0^1
				\left[\frac{r^{n-1}}{(\lambda_j+r)^{n-1+\delta}}
				+\frac{r^{n-2}}{(\lambda_j+r)^{n-2+\delta}}\right]\,\dd r\right)\\
				&\le C\lambda_j^\delta
				\left(1+\int_0^1(\lambda_j+r)^{-\delta}\,\dd r\right)\\
				&\le CH_\delta(\lambda_j).
			\end{aligned}
		\end{equation}
		
		Let $r_*$ be as in Lemma~\ref{manifold:fermi-structure},
		let $\Phi_j\coloneqq\Phi_{P_j}$ be the Fermi parametrization at $P_j$, and set $h_j\coloneqq\Phi_j^*g$.
		Fix $0<\rho<\min\{r_*/8,1/8\}$ and set
		$\widehat w_j\coloneqq w_j\circ\Phi_j$ on $\overline{B_{2\rho}^+}$.
		By Lemma~\ref{manifold:fermi-structure} and \eqref{v4:distance-weighted-energy},
		\begin{equation}\label{shared:coordinate-weighted-gradient}
			\begin{aligned}
				\int_{B_{2\rho}^+}\abs{x}\,\abs{\nabla\widehat w_j}^p\,\dd x
				&\le C\int_{B_{2\rho}^+}d_j(\Phi_j(x))
				\abs{\nabla_{h_j}\widehat w_j}_{h_j}^pJ_j\,\dd x
				=C\int_{\Phi_j(B_{2\rho}^+)}d_j\abs{\nabla_gw_j}_g^p\,\dd v_g\\
				&\le C\int_{\mathcal{M}}(\lambda_j+d_j)\abs{\nabla_gw_j}_g^p\,\dd v_g
				\le CH_\delta(\lambda_j),
			\end{aligned}
		\end{equation}
		where $J_j\coloneqq\sqrt{\det h_j}$.
		Since $\abs{x}\ge\rho$ on $B_{2\rho}^+\setminus B_\rho^+$, this yields
		\[
		\int_{B_{2\rho}^+\setminus B_\rho^+}\abs{\nabla\widehat w_j}^p\,\dd x
		\le C\rho^{-1}H_\delta(\lambda_j).
		\]
		By \eqref{shared:comparison-decay} and \eqref{manifold:distance-comparison},
		$\widehat w_j(x)^p\le C\lambda_j^\delta(\lambda_j+\abs{x})^{-ps}$ on $B_{2\rho}^+\setminus B_\rho^+$. Consequently,
		\[
		\begin{aligned}
			\int_{B_{2\rho}^+\setminus B_\rho^+}\widehat w_j^p\,\dd x
			\le C\lambda_j^\delta\int_{B_{2\rho}^+\setminus B_\rho^+}
			(\lambda_j+\abs{x})^{-ps}\,\dd x\le C\rho^{n-ps}\lambda_j^\delta
			\le C \rho^{n-ps} H_\delta(\lambda_j).
		\end{aligned}
		\]
		Choose $\chi\in C_c^\infty(B_{2\rho})$ with $0\le\chi\le1$, $\chi=1$ in $B_\rho$, and $\abs{\nabla\chi}\le C/\rho$.
		Set $f_j\coloneqq\chi\widehat w_j$ and extend it by zero to $\mathbb R^n_+$.
		The preceding two estimates give
		\[
		\begin{aligned}
			\int_{B_{2\rho}^+\setminus B_\rho^+}\abs{\nabla f_j}^p\,\dd x
			\le C\int_{B_{2\rho}^+\setminus B_\rho^+}\abs{\nabla\widehat w_j}^p\,\dd x
			+C\rho^{-p}\int_{B_{2\rho}^+\setminus B_\rho^+}\widehat w_j^p\,\dd x\le C_\rho H_\delta(\lambda_j).
		\end{aligned}
		\]
		Since $\chi=1$ in $B_\rho$, \eqref{manifold:density-bounds} and
		\eqref{shared:coordinate-weighted-gradient} imply
		\[
		\begin{aligned}
			\int_{B_\rho^+}\abs{\nabla f_j}^p\,\dd x
			=\int_{B_\rho^+}\abs{\nabla\widehat w_j}^p\,\dd x
			&\le\int_{\Phi_j(B_\rho^+)}\abs{\nabla_gw_j}_g^p\,\dd v_g
			+C\int_{B_\rho^+}\abs{x}\,\abs{\nabla\widehat w_j}^p\,\dd x\\
			&\le\int_{\mathcal{M}}\abs{\nabla_gw_j}_g^p\,\dd v_g+CH_\delta(\lambda_j).
		\end{aligned}
		\]
		Combining the two estimates, we obtain
		\begin{equation}\label{shared:flat-gradient-bound}
			\int_{\mathbb R^n_+}\abs{\nabla f_j}^p\,\dd x
			\le\int_{\mathcal{M}}\abs{\nabla_gw_j}_g^p\,\dd v_g+CH_\delta(\lambda_j).
		\end{equation}
		
		\smallskip\noindent{\textbf{Step~2.}} {\textit{Comparison of the boundary norms.}}
		Since $0\le\chi\le1$ and $\chi=1$ in $B_\rho$, we use
		\eqref{shared:comparison-decay} and \eqref{manifold:distance-comparison} to obtain
		\[
		\begin{aligned}
			&0\le\norm{w_j}_{L^q(\partial\mathcal M)}^q
			-\int_{\partial'B_{2\rho}^+}f_j^qJ_j\,\dd y\le\int_{\partial\mathcal M\setminus\Phi_j(\partial'B_\rho^+)}w_j^q\,\dd\sigma_g
			\le C\lambda_j^{q\delta/p}.
		\end{aligned}
		\]
		Since $(a+b)^{p/q}\le a^{p/q}+b^{p/q}$ for $a,b\ge0$, we use \eqref{manifold:density-bounds} to obtain
		\[
		\begin{aligned}
			\norm{w_j}_{L^q(\partial\mathcal M)}^p
			&\le\left(\int_{\partial'B_{2\rho}^+}f_j^qJ_j\,\dd y\right)^{p/q}
			+C\lambda_j^\delta\\
			&\le \norm{f_j}_{L^q(\partial\mathbb R^n_+)}^p
			+\norm{f_j^p(J_j^{p/q}-1)}_{L^{q/p}(\partial'B_{2\rho}^+)}
			+C\lambda_j^\delta\\
			&\le\norm{f_j}_{L^q(\partial\mathbb R^n_+)}^p
			+C\left(\int_{\partial'B_{2\rho}^+}\abs{y}^{q/p}\widehat w_j^q\,\dd y\right)^{p/q}
			+C\lambda_j^\delta.
		\end{aligned}
		\]
		Since $sq=n-1+q\delta/p$, \eqref{shared:comparison-decay},
		\eqref{manifold:distance-comparison}, and \eqref{shared:H-delta} give
		\[
		\begin{aligned}
			\left(\int_{\partial'B_{2\rho}^+}\abs{y}^{q/p}\widehat w_j^q\,\dd y\right)^{p/q}
			&\le C\lambda_j^\delta
			\left(\int_0^{2\rho}(\lambda_j+r)^{-1+(1-\delta)q/p}\,\dd r\right)^{p/q}\le CH_\delta(\lambda_j).
		\end{aligned}
		\]
		Combining these estimates with \eqref{sharp-half-trace} and
		\eqref{shared:flat-gradient-bound} yields
		\[
		\begin{aligned}
			\norm{w_j}_{L^q(\partial\mathcal M)}^p
			&\le\norm{f_j}_{L^q(\partial\mathbb R^n_+)}^p+CH_\delta(\lambda_j)\\
			&\le K^p\norm{\nabla f_j}_{L^p(\mathbb R^n_+)}^p+CH_\delta(\lambda_j)\\
			&\le K^p\norm{\nabla_gw_j}_{L^p(\mathcal M)}^p+CH_\delta(\lambda_j).
		\end{aligned}
		\]
		This completes the proof of Lemma~\ref{shared:geometric-comparison}.
	\end{proof}
	
	At $\theta=p$, applying Lemma~\ref{shared:geometric-comparison} to $u_j$ gives an upper bound for $j\norm{u_j}_{L^p(\partial\mathcal M)}^p$.
	
	\begin{lemmacorollary}\label{shared:cor:penalty-upper}
		Assume that $\theta=p$, and let $(u_j,P_j,\lambda_j)$ be the subsequence in Proposition~\ref{manifold:concentration}.
		Then, for every $0<\delta\le\alpha$ and all sufficiently large $j$,
		\[
		\begin{aligned}
			j\norm{u_j}_{L^p(\partial\mathcal M)}^p
			<1-K^p\norm{\nabla_gu_j}_{L^p(\mathcal M)}^p&\le CH_\delta(\lambda_j),
		\end{aligned}
		\]
		where $C=C(\mathcal M,g,p,\delta)>0$.
	\end{lemmacorollary}
	\begin{proof}
		
		Fix $0<\delta\le\alpha$ and set $s\coloneqq(n-p+\delta)/p$.
		Since $(n-p)/p<s\le\alpha$, \eqref{manifold:global-subalpha} implies
		\eqref{shared:comparison-decay} for $w_j=u_j$.
		For every nonnegative $\phi\in W^{1,p}(\mathcal{M})$, it follows from \eqref{review:sequence-robin-equation} at $\theta=p$ and \eqref{v13:global-boundary-potential} that
		
		\[
		\begin{aligned}
			\int_{\mathcal{M}}\abs{\nabla_gu_j}_g^{p-2}
			\langle\nabla_gu_j,\nabla_g\phi\rangle_g\,\dd v_g
			&=\frac1{K^p}\int_{\partial \mathcal{M}}
			\bigl(\mu_{j,p}u_j^{q-p}-j\bigr)u_j^{p-1}\phi\,\dd\sigma_g\\
			&\le\frac{\mu_{j,p}}{K^p}\int_{\partial \mathcal{M}}
			u_j^{q-p}u_j^{p-1}\phi\,\dd\sigma_g\\
			&\le C\int_{\partial \mathcal{M}}
			\bigl(\lambda_j+d_g(P_j,Q)\bigr)^{1-p}
			u_j^{p-1}\phi\,\dd\sigma_g.
		\end{aligned}
		\]
		Thus \eqref{shared:comparison-pde} also holds for $w_j=u_j$.
		Applying Lemma~\ref{shared:geometric-comparison} with $\norm{u_j}_{L^q(\partial\mathcal M)}=1$ and using \eqref{review:positive-normalization}, we obtain
		\[
		\begin{aligned}
			j\norm{u_j}_{L^p(\partial\mathcal M)}^p
			=\mu_{j,p}-K^p\norm{\nabla_gu_j}_{L^p(\mathcal M)}^p
			<1-K^p\norm{\nabla_gu_j}_{L^p(\mathcal M)}^p
			\le CH_\delta(\lambda_j).
		\end{aligned}
		\]
		
	\end{proof}
	
	We next prove a lower bound for the same boundary term.
	
	\begin{lemma}\label{manifold:lower}
		Assume that $\theta=p$, and let $(u_j,P_j,\lambda_j)$ be the subsequence in
		Proposition~\ref{manifold:concentration}. Set $m\coloneqq \min\{\alpha,p-1\}$.
		Then, for all sufficiently large $j$,
		\[
		j\norm{u_j}_{L^p(\partial\mathcal M)}^p\ge
		\begin{cases}
			\begin{aligned}
				&c\lambda_j^m j^{m/(p-1)}\ln \!\dfrac1{j\lambda_j^{p-1}}, && \alpha=p-1,\\[3pt]
				&c\lambda_j^m j^{m/(p-1)}, && \alpha\ne p-1,
			\end{aligned}
		\end{cases}
		\]
		where $c=c(\mathcal M,g,p)>0$.
	\end{lemma}
	
	\begin{proof}
		
		If $\alpha>p-1$, then $m=p-1$ and \eqref{review:core-mass-lower} gives
		the stated bound. We now assume that $0<\alpha\le p-1$, so $m=\alpha$.
		Fix $R>1$ and $0<\zeta<\min\{1,\alpha\}$. For $\kappa>0$, set
		\[
		\rho_j\coloneqq \kappa j^{-1/(p-1)}.
		\]
		For fixed $\kappa$, we have $R\lambda_j<\rho_j<r_*$ for all sufficiently large $j$.
		Thus the Fermi parametrization $\Phi_j\coloneqq\Phi_{P_j}$ is defined on $B_{\rho_j}^+$.
		
		We will construct a barrier $V_j$ on $B_{\rho_j}^+\setminus\overline{B_{R\lambda_j}^+}$ satisfying
		\[
		\begin{cases}
			\begin{aligned}
				\Delta_{p,h_j}V_j&>0, && \text{in }B_{\rho_j}^+\setminus\overline{B_{R\lambda_j}^+},\\[2pt]
				K^p\abs{\nabla_{h_j}V_j}_{h_j}^{p-2}\partial_\nu V_j+j(V_j)_+^{p-1}&\le0, && \text{on }\partial'B_{\rho_j}^+\setminus\overline{\partial'B_{R\lambda_j}^+},\\[2pt]
				(V_j)_+&\le u_j\circ\Phi_j, && \text{on }\partial''B_{R\lambda_j}^+,\\[2pt]
				V_j&<0, && \text{on }\partial''B_{\rho_j}^+,
			\end{aligned}
		\end{cases}
		\]
		and, for any fixed $0<\varepsilon<1$ with $2\varepsilon^\alpha\le1/4$,
		\begin{equation}\label{opt:eq:barrierbounds}
			V_j\ge\frac{c_1}{2}\lambda_j^{\alpha/p}r^{-\alpha},
			\qquad R\lambda_j\le r\le\varepsilon\rho_j.
		\end{equation}
		Given such a barrier, Lemma~\ref{manifold:positive-part}
		allows us to apply Lemma~\ref{lem:boundary-potential-comparison} with
		$u=(V_j)_+$ and $v=u_j\circ\Phi_j$, yielding
		\[
		(V_j)_+\le u_j\circ\Phi_j,
		\qquad\text{on }\overline{B_{\rho_j}^{+}}\setminus B_{R\lambda_j}.
		\]
		By \eqref{review:original-core-penalty}, $j\lambda_j^{p-1}\to0$, so
		$R\lambda_j\le\varepsilon\rho_j/2$ for large $j$.
		Using \eqref{opt:eq:barrierbounds}, we obtain
		\[
		\begin{aligned}
			j\norm{u_j}_{L^p(\partial\mathcal M)}^p
			&\ge j\int_{\Phi_j(\partial'B_{\varepsilon\rho_j}^+
				\setminus\overline{\partial'B_{R\lambda_j}^+})}
			u_j^p\,\dd\sigma_g\\
			&\ge cj\lambda_j^\alpha
			\int_{R\lambda_j}^{\varepsilon\rho_j}
			r^{p-2-\alpha}\,\dd r
			\ge cj\lambda_j^\alpha
			\begin{cases}
				\begin{aligned}
					&\rho_j^{p-1-\alpha}, && \alpha<p-1,\\
					&\ln(\rho_j/\lambda_j), && \alpha=p-1.
				\end{aligned}
			\end{cases}
		\end{aligned}
		\]
		Substituting $\rho_j=\kappa j^{-1/(p-1)}$ gives the stated lower bound.
		
		It remains to construct the barrier.
		Set
		\[
		0<\gamma\coloneqq
		\frac{\zeta(\alpha-\zeta)}
		{2[\zeta(\alpha-\zeta)+\alpha+1]}<\frac12,
		\qquad \omega_n\coloneqq t/r,
		\]
		and, for $\tau,\kappa,c_1>0$ to be chosen later, define
		\[
		V_j(x)\coloneqq c_1\lambda_j^{\alpha/p}
		\Bigl[r^{-\alpha}
		+\tau\rho_j^{-\zeta}r^{-\alpha+\zeta}(-1+\gamma\omega_n)
		-2\rho_j^{-\alpha}\Bigr].
		\]
		
		\smallskip\noindent{\textbf{Step~1.}} {\textit{We show that $\Delta_{p,h_j}V_j>0$ in $B_{\rho_j}^+\setminus\overline{B_{R\lambda_j}^+}$.}}
		Write
		\[
		\psi_j(x)\coloneqq \tau\rho_j^{-\zeta}r^{-\alpha+\zeta}
		(-1+\gamma\omega_n),
		\qquad
		V_j=c_1\lambda_j^{\alpha/p}
		(r^{-\alpha}+\psi_j-2\rho_j^{-\alpha}).
		\]
		A direct computation gives a constant $C_\psi=C_{\psi}(n,p,\zeta)>0$ such that
		\[
		\sum_{\ell=0}^2r^{\alpha+\ell}\abs{\nabla^\ell\psi_j}
		\le C_\psi\tau(r/\rho_j)^\zeta
		\le C_\psi\tau.
		\]
		Using \eqref{review:original-linearization-formulas}, we obtain
		\[
		\begin{aligned}
			\mathscr{L}\psi_j
			=\alpha^{p-2}(p-1)\zeta(\alpha-\zeta)\,
			\tau\rho_j^{-\zeta}r^{-n+\zeta}(1-\omega_n/2)
			\ge\frac{\alpha^{p-2}(p-1)\zeta(\alpha-\zeta)}{2}
			\tau\rho_j^{-\zeta}r^{-n+\zeta}.
		\end{aligned}
		\]
		Choose $\tau = \tau (n,p,\zeta)>0$ sufficiently small so that $C_\psi\tau\le\alpha/2$.
		By
		Lemma~\ref{manifold:radial-error}, there exists $C=C(\mathcal{M},g,p,\zeta)>0$, such that
		\[
		\abs{(c_1\lambda_j^{\alpha/p})^{1-p}
			\Delta_{p,h_j}V_j-\mathscr{L}\psi_j}
		\le Cr^{-n}\bigl[\tau^2(r/\rho_j)^{2\zeta}+r\bigr].
		\]
		Since $r\le\rho_j$ and $\zeta<1$, we obtain
		\[
		\begin{aligned}
			(c_1\lambda_j^{\alpha/p})^{1-p}\Delta_{p,h_j}V_j
			& \geq \mathscr{L}\psi_j-\abs{(c_1\lambda_j^{\alpha/p})^{1-p}
				\Delta_{p,h_j}V_j-\mathscr{L}\psi_j} \\
			&\ge\rho_j^{-\zeta}r^{-n+\zeta}
			\Bigl[\frac{\alpha^{p-2}(p-1)\zeta(\alpha-\zeta)}{2}\tau
			-C\tau^2(r/\rho_j)^\zeta
			-C\rho_j^\zeta r^{1-\zeta}\Bigr]\\
			&\ge\rho_j^{-\zeta}r^{-n+\zeta}
			\Bigl[\frac{\alpha^{p-2}(p-1)\zeta(\alpha-\zeta)}{2}\tau
			-C\tau^2-C\rho_j\Bigr]>0.
		\end{aligned}
		\]
		The last inequality holds for a sufficiently small fixed $\tau=\tau(\mathcal{M},g,p,\alpha,\zeta)>0$ and, once $\kappa$ is fixed, for all sufficiently large $j$.
		
		\smallskip\noindent{\textbf{Step~2.}} {\textit{We show that $K^p\abs{\nabla_{h_j}V_j}_{h_j}^{p-2}\partial_\nu V_j+j(V_j)_+^{p-1}\le0$ on $\partial'B_{\rho_j}^+\setminus\overline{\partial'B_{R\lambda_j}^+}$.}}
		Since $0<\gamma<1/2$ and $0\le\omega_n\le1$, we have $\psi_j\le0$. Hence
		
		\[
		0\le(V_j)_+\le c_1\lambda_j^{\alpha/p}r^{-\alpha}.
		\]
		The derivative estimate for $\psi_j$ from Step~1 and \eqref{manifold:metric-bounds} give
		\[
		\frac{\alpha c_1}{2\sqrt\Lambda}\lambda_j^{\alpha/p}r^{-\alpha-1}
		\le \abs{\nabla_{h_j}V_j}_{h_j}
		\le 2\sqrt\Lambda\alpha c_1\lambda_j^{\alpha/p}r^{-\alpha-1},
		\]
		where $\Lambda=\Lambda(\mathcal M,g)\ge1$ is chosen so that
		\eqref{manifold:metric-bounds}--\eqref{manifold:distance-comparison} hold with $C=\Lambda$.
		On $t=0$, we have
		\begin{equation*}
			-\partial_\nu V_j
			=c_1\lambda_j^{\alpha/p}\tau\gamma
			\rho_j^{-\zeta}r^{-\alpha+\zeta-1}.
		\end{equation*}
		Since $\zeta<\alpha\le p-1$ and $r\le\rho_j$,
		$j\rho_j^\zeta r^{p-1-\zeta}\le j\rho_j^{p-1}=\kappa^{p-1}$.
		Combining these estimates, we obtain
		\[
		\begin{aligned}
			K^p\abs{\nabla_{h_j}V_j}_{h_j}^{p-2}\partial_\nu V_j+j(V_j)_+^{p-1}
			&\le(c_1\lambda_j^{\alpha/p})^{p-1}
			\rho_j^{-\zeta}r^{-(n-1)+\zeta}
			\Bigl[-K^p\gamma\alpha^{p-2}\tau
			(2\sqrt\Lambda)^{-\abs{2-p}}
			+j\rho_j^\zeta r^{p-1-\zeta}\Bigr]\\
			&\le(c_1\lambda_j^{\alpha/p})^{p-1}
			\rho_j^{-\zeta}r^{-(n-1)+\zeta}
			\Bigl[-K^p\gamma\alpha^{p-2}\tau
			(2\sqrt\Lambda)^{-\abs{2-p}}
			+\kappa^{p-1}\Bigr] \leq 0.
		\end{aligned}
		\]
		For fixed $\tau>0$, the last inequality holds if $\kappa>0$ is sufficiently small.
		
		\smallskip\noindent{\textbf{Step~3.}} {\textit{We show that $(V_j)_+\le u_j\circ\Phi_j$ on $\partial''B_{R\lambda_j}^+$.}}
		By \eqref{manifold:distance-comparison}, $d_g(P_j,\Phi_j(x))\le\Lambda R\lambda_j$ on $\partial''B_{R\lambda_j}^+$. Combining the upper bound for $(V_j)_+$ from Step~2 with \eqref{review:sequence-core-upper} gives
		\[
		(V_j)_+
		\le c_1R^{-\alpha}\lambda_j^{-(n-p)/p}
		\le\frac12c_{\Lambda R}\lambda_j^{-(n-p)/p}
		\le u_j\circ\Phi_j, \quad \text{on }\partial''B_{R\lambda_j}^+,
		\]
		provided $ 0<c_1\le c_{\Lambda R}R^\alpha/2$, where $c_{\Lambda R}$ is the constant in \eqref{review:sequence-core-upper}.
		
		\smallskip\noindent{\textbf{Step~4.}} {\textit{We show that $V_j<0$ on $\partial''B_{\rho_j}^+$.}}
		Since $\psi_j\le0$, we have
		\[
		V_j\le c_1\lambda_j^{\alpha/p}
		(\rho_j^{-\alpha}-2\rho_j^{-\alpha})
		=-c_1\lambda_j^{\alpha/p}\rho_j^{-\alpha}<0, \quad \text{on }\partial''B_{\rho_j}^+.
		\]
		
		\smallskip\noindent{\textbf{Step~5.}} {\textit{We prove \eqref{opt:eq:barrierbounds}.}}
		We have $\psi_j\ge-\tau\rho_j^{-\zeta}r^{-\alpha+\zeta}$.
		Hence, for $R\lambda_j\le r\le\varepsilon\rho_j$,
		\[
		\begin{aligned}
			V_j
			\ge c_1\lambda_j^{\alpha/p}r^{-\alpha}
			\bigl[1-\tau(r/\rho_j)^\zeta-2(r/\rho_j)^\alpha\bigr]
			\ge c_1\lambda_j^{\alpha/p}r^{-\alpha}
			(1-\tau-2\varepsilon^\alpha)
			\ge\frac{c_1}{2}\lambda_j^{\alpha/p}r^{-\alpha},
		\end{aligned}
		\]
		where the last inequality holds under the additional restriction $\tau\le1/4$.
		This completes the proof.
	\end{proof}
	
	We conclude this section with an estimate for $\theta>p$.
	
	\begin{lemma}\label{super:truncated-deficit}
		Fix $p<\theta\le q$ with $(p-1)\theta\le\min\{p,n-1\}$, and let $(u_j,P_j,\lambda_j)$ be the subsequence in
		Proposition~\ref{manifold:concentration}.
		Assume that $\sup_{j\in\mathbb N} j\norm{u_j}_{L^p(\partial\mathcal M)}^{\theta-p}<\infty$.
		Then, for all sufficiently large $j$,
		\[
		C\norm{u_j}_{L^p(\partial\mathcal M)}^\theta \ge 1-K^p\norm{\nabla_gu_j}_{L^p(\mathcal M)}^p,
		\]
		where $C>0$ depends only on $\mathcal M,g,p,\theta$ and $\sup_{j\in\mathbb N} j\norm{u_j}_{L^p(\partial\mathcal M)}^{\theta-p}$.
	\end{lemma}
	\begin{proof}
		{\textbf{Step~1.} \textit{Fix $\rho>0$ sufficiently small. We show that, for all sufficiently large $j$,}}
		\[
		\sup_{\mathcal M\setminus\Phi_j(B_{\rho}^+\cup\partial'B_{\rho}^+)}u_j
		\le C_\rho\norm{u_j}_{L^p(\partial\mathcal M)}.
		\]
		Set
		\[
		\Omega\coloneqq \mathcal M\setminus\Phi_P(\overline{B_{\rho/2}^+}),\qquad
		V\coloneqq \mathcal M\setminus\Phi_P(\overline{B_{3\rho/4}^+}).
		\]
		For sufficiently small $\rho$, $\Omega$ is connected, $V\Subset \Omega$, and $\abs{V\cap\partial\mathcal M}_g>0$.
		Since $P_j\to P$ and $3\rho/4<\rho$, we have
		$\mathcal M\setminus\Phi_j(B_{\rho}^+\cup\partial'B_{\rho}^+)\subset V$ for all large $j$.
		On $\Omega$, \eqref{review:sequence-robin-equation} becomes
		\[
		\begin{cases}
			\begin{aligned}
				-\Delta_{p,g}u_j&=0, && \text{in }\Omega\setminus\partial\mathcal M,\\[2pt]
				\abs{\nabla_g u_j}_g^{p-2}\partial_\nu u_j&=f_j u_j^{p-1}, && \text{on }\Omega\cap\partial\mathcal M,
			\end{aligned}
		\end{cases}
		\]
		where  $f_j\coloneqq c_j^{-1}(\mu_{j,\theta}u_j^{q-p}-j\norm{u_j}_{L^p(\partial\mathcal M)}^{\theta-p})$, and we recall
		$c_j=K^{\theta}\norm{\nabla_g u_j}_{L^p(\mathcal M)}^{\theta-p}$.
		
		For large $j$, $d_g(P_j,\Omega)\ge \tfrac12 d_g(P,\Omega)>0$, so
		\eqref{review:sequence-weak-decay} gives $\norm{u_j}_{L^\infty(\Omega)}\to0$.
		By \eqref{revision:principal-coefficient}, $c_j\ge K^p/2$ for large $j$.
		Since $q>p$ and $\mu_{j,\theta}<1$, we have
		$\norm{f_j}_{L^\infty(\Omega\cap\partial\mathcal M)}\le C$ for all sufficiently large $j$,
		where $C>0$ has the same dependence as in the statement.
		By Lemma~\ref{manifold:boundary-estimates}(ii),
		\[
		\begin{aligned}
			\sup_{\mathcal M\setminus\Phi_j(B_{\rho}^+\cup\partial'B_{\rho}^+)}u_j
			\le \sup_Vu_j\le C_\rho\inf_Vu_j
			\le C_\rho\norm{u_j}_{L^p(\partial\mathcal M)},
		\end{aligned}
		\]
		where
		$C_\rho$ can be chosen independently of $P$ using the same compactness argument as in the proof of Lemma~\ref{manifold:barrier-to-decay}.
		
		\smallskip\noindent{\textbf{Step~2.}} {\textit{For each $0<\delta<\alpha$, we choose $M_j$ so that $w_j\coloneqq (u_j-M_j)_+$ satisfies}}
		\begin{equation}\label{super:eq:flatcompare}
			\norm{w_j}_{L^q(\partial\mathcal M)}^p\le K^p\norm{\nabla_gw_j}_{L^p(\mathcal M)}^p+CH_\delta(\lambda_j).
		\end{equation}
		Let $\rho>0$ be sufficiently small, to be fixed below.
		Set $M_j\coloneqq2C_\rho\norm{u_j}_{L^p(\partial\mathcal M)}$, where $C_\rho$ is the constant from Step~1.
		
		We check the hypotheses of Lemma~\ref{shared:geometric-comparison} for $w_j$.
		By Step~1, $u_j\le M_j/2$ outside
		$\Phi_j(B_{\rho}^+\cup\partial'B_{\rho}^+)$, so
		$\supp w_j\subset\Phi_j(B_{\rho}^+\cup\partial'B_{\rho}^+)$.
		Since $\theta\le q$ and $0<\norm{u_j}_{L^p(\partial\mathcal M)}<j^{-1/\theta}$, we have
		\[
		\frac{j\norm{u_j}_{L^p(\partial\mathcal M)}^{\theta-p}}{(2M_j)^{q-p}}
		=(4C_\rho)^{p-q}j\norm{u_j}_{L^p(\partial\mathcal M)}^{\theta-q}
		\ge(4C_\rho)^{p-q}j\to\infty.
		\]
		Thus $j\norm{u_j}_{L^p(\partial\mathcal M)}^{\theta-p}\ge\mu_{j,\theta}(2M_j)^{q-p}$ for large $j$.
		As in the proof of Lemma~\ref{manifold:barrier-to-decay}, for every nonnegative $\phi\in W^{1,p}(\mathcal M)$,
		\[
		\begin{aligned}
			\int_{\mathcal M}\abs{\nabla_gw_j}_g^{p-2}
			\langle\nabla_gw_j,\nabla_g\phi\rangle_g\,\dd v_g
			&\le\frac{2^{p-1}\mu_{j,\theta}}{c_j}
			\int_{\partial\mathcal M}u_j^{q-p}w_j^{p-1}\phi\,\dd\sigma_g\\
			&\le C\int_{\partial\mathcal M}
			\bigl(\lambda_j+d_g(P_j,Q)\bigr)^{1-p}w_j^{p-1}\phi\,\dd\sigma_g,
		\end{aligned}
		\]
		where we used \eqref{revision:principal-coefficient}
		and \eqref{v13:global-boundary-potential} in the last inequality.
		
		To verify \eqref{shared:comparison-decay}, set
		$s\coloneqq(n-p+\delta)/p$.
		Since $(n-p)/p<s<\alpha$, we choose $R$, $\rho$, and $W_j$ as in
		Lemma~\ref{manifold:upper-barrier-construction}, decreasing $\rho$ if necessary so that Step~1 applies.
		Set
		$v\coloneqq2R^s\lambda_j^{s-(n-p)/p}W_j\circ\Phi_j^{-1}$.
		By Lemma~\ref{lem:boundary-potential-comparison}, $w_j\le v$ on
		$\Phi_j(B_\rho^+\setminus\overline{B_{R\lambda_j}^+})$.
		Since $w_j=0$ outside $\Phi_j(B_\rho^+\cup\partial'B_\rho^+)$,
		the bounds $W_j\le2r^{-s}$ and $w_j\le\lambda_j^{-(n-p)/p}$, together with
		\eqref{manifold:distance-comparison}, give \eqref{shared:comparison-decay}.
		By Lemma~\ref{shared:geometric-comparison}, we obtain \eqref{super:eq:flatcompare}.
		
		\smallskip\noindent{\textbf{Step~3.}} {\textit{We choose $0<\delta<\alpha$ such that}}
		\[
		H_\delta(\lambda_j)\le C\norm{u_j}_{L^p(\partial\mathcal M)}^\theta,\qquad
		1-\norm{w_j}_{L^q(\partial\mathcal M)}^p\le C\norm{u_j}_{L^p(\partial\mathcal M)}^\theta.
		\]
		Since $\theta>p$ and $(p-1)\theta\le\min\{p,n-1\}$, we have
		\[
		\frac{(p-1)\theta}{p}<\theta-1\le\frac{n-p}{p-1}=\alpha,\qquad
		\frac{(p-1)\theta}{p}\le1 .
		\]
		Choose $(p-1)\theta/p<\delta<\alpha$ with $\delta\ne1$.
		By \eqref{shared:H-delta} and \eqref{review:core-mass-lower},
		\[
		H_\delta(\lambda_j)=\lambda_j^{\min\{\delta,1\}}
		\le C\norm{u_j}_{L^p(\partial\mathcal M)}^{p\min\{\delta,1\}/(p-1)}
		\le C\norm{u_j}_{L^p(\partial\mathcal M)}^\theta .
		\]
		
		To estimate $1-\norm{w_j}_{L^q(\partial\mathcal M)}^p$, we use
		$(\theta-1)/p+(q-\theta)/q\le1$ and $\norm{u_j}_{L^q(\partial\mathcal M)}=1$ to obtain
		\[
		\int_{\partial\mathcal M}u_j^{q-1}\,\dd\sigma_g
		\le C\norm{u_j}_{L^p(\partial\mathcal M)}^{\theta-1}\norm{u_j}_{L^q(\partial\mathcal M)}^{q-\theta}
		= C\norm{u_j}_{L^p(\partial\mathcal M)}^{\theta-1}.
		\]
		Since $0\le u_j-w_j\le M_j=2C_\rho\norm{u_j}_{L^p(\partial\mathcal M)}$, the mean value theorem and
		the preceding integral estimate yield
		\[
		\begin{aligned}
			0\le1-\norm{w_j}_{L^q(\partial\mathcal M)}^p
			\le1-\norm{w_j}_{L^q(\partial\mathcal M)}^q
			=\int_{\partial\mathcal M}(u_j^q-w_j^q)\,\dd\sigma_g
			\le qM_j\int_{\partial\mathcal M}u_j^{q-1}\,\dd\sigma_g
			\le C\norm{u_j}_{L^p(\partial\mathcal M)}^\theta .
		\end{aligned}
		\]
		Using $\abs{\nabla_g w_j}_g\le\abs{\nabla_g u_j}_g$ a.e., \eqref{super:eq:flatcompare}, and the preceding two bounds, we obtain
		\begin{align*}
			1-K^p\norm{\nabla_g u_j}_{L^p(\mathcal M)}^p
			&\le \bigl(\norm{w_j}_{L^q(\partial\mathcal M)}^p-K^p\norm{\nabla_g w_j}_{L^p(\mathcal M)}^p\bigr)
			+\bigl(1-\norm{w_j}_{L^q(\partial\mathcal M)}^p\bigr)\\
			&\le CH_\delta(\lambda_j)+1-\norm{w_j}_{L^q(\partial\mathcal M)}^p
			\le C\norm{u_j}_{L^p(\partial\mathcal M)}^\theta. \qedhere
		\end{align*}
	\end{proof}
	
	\section{Proof of the main results}\label{integrated:completion}
	We first prove the inequality at $\theta=p$ in the range stated in Theorem~\ref{intro:natural-power}.
	Recall $\alpha=(n-p)/(p-1)$ and set $m\coloneqq \min\{\alpha,p-1\}$.
	
	\begin{proof}[Proof of Theorem~\ref{intro:natural-power}]
		
		It follows from Proposition~\ref{necessary:upper-bounds} that \eqref{integrated:Ptheta} fails on the Euclidean unit ball at $\theta=p$ when $n\ge4$ and $2<p\le(n+1)/2$.
		It remains to prove the inequality when $p\le2$ or $p>(n+1)/2$.
		Suppose by contradiction that \eqref{integrated:Ptheta} fails at $\theta=p$ on some fixed $(\mathcal M,g)$.
		Then $\mu_{j,p}<1$ for every $j$ by \eqref{super:eq:min}.
		By Proposition~\ref{manifold:concentration}, we may pass to a concentrating
		subsequence $(u_j,P_j,\lambda_j)$.
		For each fixed $0<\delta\le\alpha$,
		it follows from \eqref{review:positive-normalization},
		Corollary~\ref{shared:cor:penalty-upper}, and Lemma~\ref{manifold:lower} that for all sufficiently large $j$,
		\begin{equation}\label{v4:suff-trace-bounds}
			\begin{aligned}
				C_\delta H_\delta(\lambda_j)
				\ge 1-K^p\norm{\nabla_gu_j}_{L^p(\mathcal M)}^p
				&=1-\mu_{j,p}+j\norm{u_j}_{L^p(\partial\mathcal M)}^p\\
				&\ge 1-\mu_{j,p} +
				\begin{cases}
					\begin{aligned}
						&c\lambda_j^m j^{m/(p-1)}\displaystyle\ln\!\frac{1}{j\lambda_j^{p-1}}, && \text{if}~ \alpha=p-1,\\[4pt]
						&c\lambda_j^m j^{m/(p-1)}, && \text{if}~\alpha\ne p-1,
					\end{aligned}
				\end{cases}\\
				& \geq 1-\mu_{j,p} + c\lambda_j^m j^{m/(p-1)}.
			\end{aligned}
		\end{equation}
		The last inequality follows from $j\lambda_j^{p-1}\to0$ in
		\eqref{review:original-core-penalty}. The derivation of \eqref{v4:suff-trace-bounds}
		uses only $\mu_{j,p}<1$ for every $j$ and is valid for all $1<p<n$;
		we will also use it in the proof of Theorem~\ref{integrated:main}.
		
		If $n=3$ and $p=2$, then $\alpha=p-1=m=1$ and
		$H_1(\lambda_j)=\lambda_j\ln(1/\lambda_j)$.
		Taking $\delta=1$ in \eqref{v4:suff-trace-bounds} and dividing by
		$\lambda_j>0$, we obtain
		\[
		cj\ln\frac1{j\lambda_j}
		\le C_1\ln\frac1{\lambda_j}
		=C_1\ln j+C_1\ln\frac1{j\lambda_j}.
		\]
		Since $cj>C_1$ for all sufficiently large $j$, we obtain
		\[
		\ln\frac1{j\lambda_j}\le\frac{C_1\ln j}{cj-C_1}\to0.
		\]
		But $j\lambda_j\to0$, so the left-hand side tends to $+\infty$, a contradiction.
		
		If $n\ge4$ and $p=2$, then $\alpha=n-2>1$ and $m=1$.
		Taking $1<\delta=(n-1)/2<\alpha$ in \eqref{v4:suff-trace-bounds}, we obtain
		\begin{equation*}
			C_{\delta}\lambda_j=C_{\delta}H_{\delta}(\lambda_j) \ge cj\lambda_j.
		\end{equation*}
		Dividing by $\lambda_j>0$ gives $cj\le C_\delta$, contradicting $j\to\infty$.
		
		If $p<2$ or $p>(n+1)/2$, then $m<1$.
		Taking $\delta=m$ in \eqref{v4:suff-trace-bounds}, we obtain
		\begin{equation*}
			C_m\lambda_j^m=C_mH_m(\lambda_j)
			\ge cj^{m/(p-1)}\lambda_j^m.
		\end{equation*}
		Dividing by $\lambda_j^m>0$ gives $cj^{m/(p-1)}\le C_m$, again contradicting
		$j\to\infty$ since $m/(p-1)>0$.
		This completes the proof.
		
	\end{proof}
	
	\Needspace{4\baselineskip}
	We now determine the full range of powers $\theta$ for which \eqref{integrated:Ptheta} holds on every $(\mathcal M,g)$.
	
	\begin{proof}[Proof of Theorem~\ref{integrated:main}]
		Proposition~\ref{necessary:upper-bounds} gives necessity.
		For sufficiency, it is enough to establish the largest admissible power in
		each range, or every $\theta<p$ when $n\ge4$ and $p=(n+1)/2$.
		The inequalities for smaller powers then follow by the power inequality
		used before Theorem~\ref{integrated:main}.
		
		\noindent\textbf{Case~1.} {\textit{We first consider}}
		\begin{equation*}
			\begin{cases}
				\begin{aligned}
					&p \in \Bigl(\dfrac{n+1}{2},n\Bigr) \cup \{2\}, && \text{if } n \geq 3,\\[8pt]
					&\dfrac{1+\sqrt5}{2}\le p<2, && \text{if } n = 2.
				\end{aligned}
			\end{cases}
		\end{equation*}
		In these ranges, Proposition~\ref{necessary:upper-bounds} gives $\Theta(n,p)\le p$.
		By Theorem~\ref{intro:natural-power}, \eqref{integrated:Ptheta} holds at $\theta=p$, so the definition of $\Theta(n,p)$ gives $\Theta(n,p)\ge p$.
		Thus $\Theta(n,p)=p$, and hence \eqref{integrated:Ptheta} holds for $0<\theta\le p$.

		\noindent\textbf{Case~2.} {\textit{We next consider $n\ge4$ and $2<p<(n+1)/2$.}}
		In this case, Proposition~\ref{necessary:upper-bounds} gives
		\[
		\Theta(n,p)\le\theta_0\coloneqq\frac{pm}{pm-(p-1)}
		=
		\begin{cases}
			\begin{aligned}
				&\dfrac{p}{p-1}, && 2<p\le\dfrac{1+\sqrt{4n-3}}{2},\\[6pt]
				&\dfrac{p(n-p)}{p(n-p)-(p-1)^2}, && \dfrac{1+\sqrt{4n-3}}{2}<p<\dfrac{n+1}{2}.
			\end{aligned}
		\end{cases}
		\]
		Here $m=p-1$ in the first range and $m=\alpha$ in the second,
		agreeing with the corresponding formulas in \eqref{integrated:classification-high}. In both ranges, $m>1$ and $\theta_0<p$.
		
		Suppose \eqref{integrated:Ptheta} fails at $\theta_0$ on some $(\mathcal M,g)$.
		Since $\theta_0<p$, \eqref{integrated:Ptheta} also fails at $\theta = p$.
		Thus $\mu_{j,p}<1$
		for every $j$ by \eqref{super:eq:min}. As $j\to\infty$, take a
		concentrating subsequence $(u_j,P_j,\lambda_j)$ given by
		Proposition~\ref{manifold:concentration}.
		Take $1<\delta=(1+\alpha)/2<\alpha$, so that
		$H_\delta(\lambda_j)=\lambda_j$. By \eqref{v4:suff-trace-bounds},
		\[
		C_\delta\lambda_j=C_\delta H_\delta(\lambda_j)
		\ge 1-\mu_{j,p}+c\lambda_j^m j^{m/(p-1)}.
		\]
		It follows that $\lambda_j^{m-1}\le Cj^{-m/(p-1)}$, and hence
		\[
		1-\mu_{j,p}\le C_\delta\lambda_j
		\le Cj^{-m/((p-1)(m-1))}=Cj^{-\theta_0/(p-\theta_0)}.
		\]
		Since the argument applies along every subsequence, there exists $C_{\theta_0}>0$ such that
		\begin{equation}\label{opt:eq:rateequiv}
			j^{\theta_0/(p-\theta_0)}(1-\mu_{j,p})\le C_{\theta_0},\qquad j=1,2,\ldots .
		\end{equation}
		Set $A\coloneqq C_{\theta_0}+2$ and let $u\in W^{1,p}(\mathcal M)$ satisfy $\norm{u}_{L^q(\partial\mathcal M)}=1$.
		If $\norm{u}_{L^p(\partial\mathcal M)}\ge1$ or $K\norm{\nabla_g u}_{L^p(\mathcal M)}\ge1$,
		the right-hand side of \eqref{integrated:Ptheta} is at least $1$.
		Otherwise $0<\norm{u}_{L^p(\partial\mathcal M)}<1$.
		Take $j=\lceil\norm{u}_{L^p(\partial\mathcal M)}^{\theta_0-p}\rceil$, so that
		$\norm{u}_{L^p(\partial\mathcal M)}^{\theta_0-p}\le j\le2\norm{u}_{L^p(\partial\mathcal M)}^{\theta_0-p}$.
		Since $\theta_0<p$, it follows from \eqref{super:eq:min} and \eqref{opt:eq:rateequiv} that
		\[
		\begin{aligned}
			1-K^{\theta_0}\norm{\nabla_g u}_{L^p(\mathcal M)}^{\theta_0}
			&\le 1-K^p\norm{\nabla_g u}_{L^p(\mathcal M)}^p
			\le 1-\mu_{j,p}+j\norm{u}_{L^p(\partial\mathcal M)}^p\\
			&\le C_{\theta_0}j^{-\theta_0/(p-\theta_0)}+j\norm{u}_{L^p(\partial\mathcal M)}^p
			\le (C_{\theta_0}+2)\norm{u}_{L^p(\partial\mathcal M)}^{\theta_0}.
		\end{aligned}
		\]
		Thus \eqref{integrated:Ptheta} holds at $\theta_0$, a contradiction.
		Consequently, we have $\Theta(n,p)=\theta_0$, and \eqref{integrated:Ptheta} holds for every $0<\theta\le\Theta(n,p)$.
		
		\noindent\textbf{Case~3.} {\textit{We then consider $n\ge4$ and $p=(n+1)/2$.}}
		In this case, Proposition~\ref{necessary:upper-bounds} gives
		$\Theta(n,p)\le p$ and excludes $\theta=p$.
		Suppose \eqref{integrated:Ptheta} fails at some fixed $0<\theta<p$ on some $(\mathcal M,g)$.
		As in Case~2, $\mu_{j,p}<1$ for every $j$, so we may take a concentrating
		subsequence as $j\to\infty$.
		Here $\alpha=m=1$. Choose
		\[
		0<\delta=\frac{(p-1)\theta}{p+(p-2)\theta}<1,\qquad
		\frac{\delta}{(p-1)(1-\delta)}=\frac{\theta}{p-\theta}.
		\]
		Since $H_\delta(\lambda_j)=\lambda_j^\delta$, \eqref{v4:suff-trace-bounds} gives
		\[
		\lambda_j^{1-\delta}\le C_\delta j^{-1/(p-1)},\qquad
		1-\mu_{j,p}\le C_\delta\lambda_j^\delta
		\le C_\theta j^{-\theta/(p-\theta)}.
		\]
		Since the initial sequence was arbitrary, this gives the analogue of \eqref{opt:eq:rateequiv} at $\theta$.
		With $A=C_\theta+2$, the last calculation of Case~2 gives \eqref{integrated:Ptheta}, a contradiction.
		Thus $\Theta(n,p)=p$.
		
		\noindent\textbf{Case~4.}
		{\textit{We finally consider $1<p<2$ for $n\ge3$, and
				$1<p<(1+\sqrt5)/2$ for $n=2$.}}
		In these ranges, Proposition~\ref{necessary:upper-bounds} gives
		\[
		\Theta(n,p)\le \theta_1\coloneqq
		\begin{cases}
			\begin{aligned}
				&\min\Bigl\{q,\dfrac{p}{p-1}\Bigr\}, && n\ge3,\\[8pt]
				&\min\Bigl\{q,\dfrac{1}{p-1}\Bigr\}, && n=2.
			\end{aligned}
		\end{cases}
		\]
		Thus $p<\theta_1\le q$ and $(p-1)\theta_1\le\min\{p,n-1\}$,
		as required in Lemma~\ref{super:truncated-deficit}.
		
		Suppose \eqref{integrated:Ptheta} fails at $\theta_1$ on some $(\mathcal M,g)$.
		Then $\mu_{j,\theta_1}<1$ for every $j$. Take the concentrating subsequence
		of normalized minimizers given by Proposition~\ref{manifold:concentration}.
		By \eqref{review:positive-normalization},
		\[
		0<\norm{u_j}_{L^p(\partial\mathcal M)}<j^{-1/\theta_1},
		\qquad K\norm{\nabla_gu_j}_{L^p(\mathcal M)}<1.
		\]
		Using  $1-t^a\le a(1-t)$ with
		$t=K^p\norm{\nabla_gu_j}_{L^p(\mathcal M)}^p$ and $a=\theta_1/p>1$, and then
		Theorem~\ref{intro:natural-power} with $\norm{u_j}_{L^q(\partial\mathcal M)}=1$, we obtain
		\[
		\begin{aligned}
			j\norm{u_j}_{L^p(\partial\mathcal M)}^{\theta_1}
			&=\mu_{j,\theta_1}-(K\norm{\nabla_gu_j}_{L^p(\mathcal M)})^{\theta_1}
			<1-(K\norm{\nabla_gu_j}_{L^p(\mathcal M)})^{\theta_1}\\
			&\le \frac{\theta_1}{p}\bigl(1-K^p\norm{\nabla_gu_j}_{L^p(\mathcal M)}^p\bigr)
			\le \frac{\theta_1}{p}A_p\norm{u_j}_{L^p(\partial\mathcal M)}^p,
		\end{aligned}
		\]
		where $A_p$ is the remainder constant in Theorem~\ref{intro:natural-power}.
		Dividing by $\norm{u_j}_{L^p(\partial\mathcal M)}^p>0$ gives
		\[
		0<j\norm{u_j}_{L^p(\partial\mathcal M)}^{\theta_1-p}
		<\frac{\theta_1}{p}
		\frac{1-K^p\norm{\nabla_g u_j}_{L^p(\mathcal M)}^p}{\norm{u_j}_{L^p(\partial\mathcal M)}^p}
		\le\frac{\theta_1}{p}A_p.
		\]
		Then by Lemma~\ref{super:truncated-deficit}, we obtain
		\[
		j<\frac{\theta_1}{p}
		\frac{1-K^p\norm{\nabla_g u_j}_{L^p(\mathcal M)}^p}{\norm{u_j}_{L^p(\partial\mathcal M)}^{\theta_1}}
		\le\frac{\theta_1}{p}
		\frac{C\norm{u_j}_{L^p(\partial\mathcal M)}^{\theta_1}}
		{\norm{u_j}_{L^p(\partial\mathcal M)}^{\theta_1}}
		=\frac{C\theta_1}{p},
		\]
		contradicting $j\to\infty$.
		Thus \eqref{integrated:Ptheta} holds for $0<\theta\le\theta_1$, and $\Theta(n,p)=\theta_1$.
		For $n\ge3$, substituting $q=p(n-1)/(n-p)$ gives the branches
		of \eqref{integrated:classification-high} for $p<2$,
		\[
		\Theta(n,p)=\min\left\{q,\frac{p}{p-1}\right\}
		=\begin{cases}
			\begin{aligned}
				&\dfrac{p(n-1)}{n-p}, && 1<p\le 2-\dfrac1n,\\[2pt]
				&\dfrac{p}{p-1}, && 2-\dfrac1n<p<2.
			\end{aligned}
		\end{cases}
		\]
		For $n=2$, we substitute $q=p/(2-p)$ to obtain
		\[
		\Theta(2,p)=\min\left\{q,\frac1{p-1}\right\}
		=\begin{cases}
			\begin{aligned}
				&\dfrac{p}{2-p}, && 1<p\le\sqrt2,\\[2pt]
				&\dfrac1{p-1}, && \sqrt2<p<\dfrac{1+\sqrt5}{2}.
			\end{aligned}
		\end{cases}
		\]
		At $p=(1+\sqrt5)/2$, Case~1 gives $\Theta(2,p)=p=1/(p-1)$.
	\end{proof}

	\appendix
	\section{Appendices}\label{appendix:local-pde}
	\subsection{Fermi coordinates}
	
	Fix $P\in\partial \mathcal{M}$ and an orthonormal basis $\seq{E_i(P)}_{i=1}^{n-1}$ of $T_P\partial \mathcal{M}$. For $y\in\mathbb{R}^{n-1}$ near $0$ and $t\ge0$ sufficiently small, define
	\[
	Q_P(y)\coloneqq\exp_P^{\partial \mathcal{M}}\left(\sum_{i=1}^{n-1}y_iE_i(P)\right)
	\]
	and the Fermi parametrization
	\[
	\Phi_P(y,t)\coloneqq\exp^{\mathcal{M}}_{Q_P(y)}\bigl(-t\nu(Q_P(y))\bigr),
	\]
	where $\exp^{\partial \mathcal{M}}$ and $\exp^{\mathcal{M}}$ denote the Riemannian exponential maps of $(\partial \mathcal{M}, g\restriction_{\partial \mathcal{M}})$ and $(\mathcal{M},g)$, respectively.
	
	In these coordinates, write $x=(y,t)$.
	The following standard estimates hold uniformly in $P$; see \cite{LeeRiemannian}.
	
	\begin{lemma}\label{manifold:fermi-structure}
		There exist constants $r_*>0$ and $C\ge1$, depending only on $\mathcal{M}$ and $g$, such that for every $P\in\partial \mathcal{M}$, the map $\Phi_P$ is a smooth embedding of $\overline{B_{r_*}^+}$ into $\mathcal{M}$ and satisfies
		\begin{equation}\label{manifold:metric-bounds}
			\begin{gathered}
				(\Phi_P^*g)(0)=I,\qquad (\Phi_P^*g)_{nn}=1,\qquad (\Phi_P^*g)_{in}=0,
				\quad 1\le i\le n-1,\\
				C^{-1}I\le \Phi_P^*g\le C I,\qquad
				\norm{\Phi_P^*g}_{C^2(B_{r_*}^+)}\le C.
			\end{gathered}
		\end{equation}
		Moreover, for all $x\in\overline{B_{r_*}^+}$ and $y\in\overline{\partial'B_{r_*}^+}$, we have
		\begin{equation}\label{manifold:distance-comparison}
			C^{-1}\abs{x}\le d_g(P,\Phi_P(x))\le C\abs{x},\quad d_{\partial \mathcal{M}}(P,Q_P(y))=\abs{y},
		\end{equation}
		and
		\begin{equation}\label{manifold:density-bounds}
			\abs{(\Phi_P^*g)(x)-I}+\abs{J_P(x)-1}\le C\abs{x},\qquad
			\abs{J_P(y,0)-1}\le C\abs{y}^2,
		\end{equation}
		where $J_P\coloneqq\sqrt{\det(\Phi_P^*g)}$ denotes the Riemannian volume density in these coordinates.
		The induced boundary measure in these coordinates is $J_P(y,0)\,\dd y$.
	\end{lemma}
	
	\subsection[Boundary estimates for the p-Laplacian]{Boundary estimates for the $p$-Laplacian}
	
	We record the coordinate form of the $p$-Laplacian and prove
	Lemma~\ref{manifold:boundary-estimates}(ii) and Lemma~\ref{positive-small-mass-proposition}.
	
	Let $h$ be a Riemannian metric on an open set $V\subset\mathbb R^n$
	satisfying
	\begin{equation}
		\Lambda^{-1}I\le h\le\Lambda I\quad\text{and}\quad
		\norm{h}_{C^1(V)}\le\Lambda
	\end{equation}
	for some $\Lambda\ge1$. We identify $h$ with its matrix in the standard coordinates on $V$.
	
	For $\xi\in\mathbb R^n$, define
	\begin{equation}\label{manifold:field-definition}
		\mathscr{A}_h(\xi)\coloneqq
		\sqrt{\det h}
		\bigl(\xi^\T h^{-1}\xi\bigr)^{(p-2)/2}h^{-1}\xi,\quad\text{if $\xi\ne0$,\qquad and\quad } \mathscr{A}_h(0)\coloneqq0.
	\end{equation}
	Since $\nabla_h=h^{-1}\nabla$ and
	$\dd v_h=\sqrt{\det h}\,\dd x$, we have, in the weak sense,
	\[
	\Delta_{p,h}w
	=\frac1{\sqrt{\det h}}\div\mathscr{A}_h(\nabla w).
	\]
	Here $\div$ denotes the Euclidean divergence.
	
	The structural properties below follow directly from \eqref{manifold:field-definition}.
	\begin{lemma}
		There exists $C>0$, depending only on $n,p,\Lambda$, such that for all $\xi,\eta\in\mathbb R^n$, the following estimates hold pointwise on $V$:
		\begin{align}
			\mathscr{A}_h(\xi)\cdot\xi&\ge C^{-1}\abs{\xi}^p,\qquad
			\abs{\mathscr{A}_h(\xi)}+\abs{\nabla_x\mathscr{A}_h(\xi)}
			\le C\abs{\xi}^{p-1},\\
			C^{-1}\abs{\xi}^{p-2}\abs{\eta}^2
			&\le \nabla_\xi\mathscr{A}_h(\xi)\eta\cdot\eta
			\le C\abs{\xi}^{p-2}\abs{\eta}^2,\qquad \xi\ne0.\nonumber
		\end{align}
		Moreover, $\mathscr{A}_h(\xi)$ is strictly monotone in $\xi$:
		\begin{equation}
			\bigl(\mathscr{A}_h(\xi)-\mathscr{A}_h(\eta)\bigr)
			\cdot(\xi-\eta)>0,\qquad \xi\ne\eta.
		\end{equation}
	\end{lemma}
	
	Let $w\in W^{1,p}(B_2^+)$ and $f\in L^{q/(q-1)}(\partial'B_2^+)$ satisfy
	\[
	\begin{cases}
		\begin{aligned}
			\Delta_{p,h}w&=0, && \text{in }B_2^+,\\
			\abs{\nabla_hw}_h^{p-2}\partial_\nu w&=f, && \text{on }\partial'B_2^+.
		\end{aligned}
	\end{cases}
	\]
	A direct calculation yields
	\[
	\int_{B_2^+}\mathscr A_h(\nabla w)\cdot\nabla\phi\,\dd x
	=\int_{\partial'B_2^+}f\phi\,\dd\sigma_h,
	\qquad \dd\sigma_h=\sqrt{\det(h\restriction_{\partial'B_2^+})}\,\dd y,
	\]
	for all $\phi\in W^{1,p}(B_2^+)$ vanishing near $\partial''B_2^+$.
	
	To prove Lemma~\ref{manifold:boundary-estimates}(ii) and Lemma~\ref{positive-small-mass-proposition}, it suffices by the interior estimates of Serrin~\cite{Serrin} to work near $P\in\partial\mathcal{M}$ in rescaled Fermi coordinates on $B_2^+$, with $h(z)\coloneqq(\Phi_P^*g)(az)$ at scale $a$.
	By abuse of notation, we write $u$ for the rescaled function and use the same convention for the coefficients.
	
	\begin{proof}[Proof of Lemma~\ref{manifold:boundary-estimates}(ii)]
		Set $w\coloneqq u+\varepsilon$, where $\varepsilon>0$.
		All constants below depend only on $n,p,\Lambda$ and an upper bound for
		$\norm{\beta}_{L^\infty(\partial'B_2^+)}$, and are independent of $\varepsilon$.
		
		Let $0\le\eta\le1$ be a cutoff function vanishing near $\partial''B_2^+$.
		Testing with $\eta^pw^{1-p}$, we obtain
		\[
		\int_{B_2^+}\eta^p\abs{\nabla\log w}^p\,\dd x
		\le C\int_{B_2^+}\abs{\nabla\eta}^p\,\dd x
		+C\int_{\partial'B_2^+}\eta^p\,\dd y.
		\]
		By Poincar\'e's inequality, the even reflection of $\log w$ has uniformly
		bounded BMO seminorm on $B_{3/2}$. The John--Nirenberg inequality
		\cite{JohnNirenberg} therefore gives, for some $t_0>0$,
		\begin{equation}\label{revision:harnack-moment-product}
			\left(\dashint_{B_{3/2}^+}w^{t_0}\,\dd x\right)
			\left(\dashint_{B_{3/2}^+}w^{-t_0}\,\dd x\right)\le C.
		\end{equation}
		
		Set $\chi\coloneqq n/(n-p)$ and decrease $t_0$ if necessary so that
		$t_0\chi^k\ne p-1$ for $k=0,1,\ldots$.
		For $t=\pm t_0\chi^k$, we test with $\eta^pw^{t-p+1}$.
		To control the boundary term, we use the trace inequality \cite{Grisvard}
		\[
		\int_{\partial'B_2^+}\abs{F}^p\,\dd y
		\le\delta\int_{B_2^+}\abs{\nabla F}^p\,\dd x
		+C_{n,p}\delta^{-1/(p-1)}\int_{B_2^+}\abs{F}^p\,\dd x,
		\qquad 0<\delta<1.
		\]
		Let $F\coloneqq \eta w^{t/p}$ and $\delta\coloneqq c(1+\abs{t}^{p-1})^{-1}$, with $c>0$ sufficiently small.
		By Young's inequality,
		\[
		\int_{B_2^+}\abs{\nabla(\eta w^{t/p})}^p\,\dd x
		\le C(1+\abs{t}^p)\int_{B_2^+}w^t
		\bigl(\abs{\nabla\eta}^p+\eta^p\bigr)\,\dd x,
		\]
		where $C$ is independent of $k$.
		As in \cite[proof of Theorem~5]{Serrin}, we use Sobolev's inequality and iteration to obtain
		\[
		\begin{aligned}
			\operatorname*{ess\,sup}_{B_1^+}w
			&\le C\left(\dashint_{B_{3/2}^+}w^{t_0}\,\dd x\right)^{1/t_0} \quad\text{and}\quad
			\operatorname*{ess\,inf}_{B_1^+}w
			&\ge C^{-1}\left(\dashint_{B_{3/2}^+}w^{-t_0}\,\dd x\right)^{-1/t_0}.
		\end{aligned}
		\]
		Combining these with \eqref{revision:harnack-moment-product}, we send
		$\varepsilon\to0$ and use Lemma~\ref{manifold:boundary-estimates}(i) to obtain $\sup_{B_1^+}u\le C\inf_{B_1^+}u$.
		A finite covering and Harnack chains, using Lemma~\ref{manifold:interior-estimates}(ii)
		on interior patches, give \eqref{integrated:harnack-estimate}.
	\end{proof}
	
	\begin{proof}[Proof of Lemma~\ref{positive-small-mass-proposition}]
		Let $0\le\eta\le1$ be a cutoff function vanishing near
		$\partial''B_2^+$. For $k>0$, set $u_k\coloneqq \min\seq{u,k}$. For $m\ge1$, we test with $\eta^p u u_k^{p(m-1)}$  to obtain
		\begin{equation}\label{positive-boundary-caccioppoli}
			\int_{B_2^+}\abs{\nabla_hF}_h^p\,\dd v_h
			\le C_0m^p\left(
			\int_{B_2^+}u^pu_k^{p(m-1)}\abs{\nabla_h\eta}_h^p\,\dd v_h
			+\int_{\partial'B_2^+}u^{q-p}\abs{F}^p\,\dd\sigma_h\right),
		\end{equation}
		where $F\coloneqq \eta u u_k^{m-1}$ and $C_0=C_0(p,K_0)\ge1$.
		
		Fix $m_0\coloneqq n/(n-p)$, so that $m_0p=p^*$.
		By H\"older's inequality and the trace inequality \cite{Grisvard},
		\[
		\begin{aligned}
			\int_{\partial'B_2^+}u^{q-p}\abs{F}^p\,\dd\sigma_h
			&\le\varepsilon_0^{q-p}\norm{F}_{L^q(\partial'B_2^+)}^p\\
			&\le S\varepsilon_0^{q-p}
			\left(\norm{\nabla_hF}_{L^p(B_2^+)}^p+\norm{F}_{L^p(B_2^+)}^p\right),
		\end{aligned}
		\]
		where $S=S(n,p,\Lambda)$.
		Choose $\varepsilon_0$ so that $C_0m_0^pS\varepsilon_0^{q-p}\le1/2$.
		Choose $\eta=1$ on $B_{3/2}^+$ and absorb the gradient term in
		\eqref{positive-boundary-caccioppoli} with $m=m_0$.
		Letting $k\to\infty$ and applying the Sobolev and trace inequalities, we obtain
		\[
		\norm{u}_{L^{m_0p^*}(B_{3/2}^+)}
		+\norm{u}_{L^{m_0q}(\partial'B_{3/2}^+)}
		\le C\norm{u}_{L^{p^*}(B_2^+)}.
		\]
		Consequently,
		\[
		\norm{u^{q-p}}_{L^s(\partial'B_{3/2}^+)}
		\le C\norm{u}_{L^{p^*}(B_2^+)}^{q-p}\le C,
		\qquad \text{where }s\coloneqq \frac{m_0q}{q-p}>\frac{n-1}{p-1}.
		\]
		
		Next, let $0\le\eta\le1$ be a cutoff function vanishing near $\partial''B_{3/2}^+$.
		Since $p<ps/(s-1)<q$, by H\"older's inequality and subcritical trace interpolation
		\cite[Proposition~2.1]{MarinoWinkert}, for $0<\delta<1$,
		\[
		\int_{\partial'B_{3/2}^+}u^{q-p}\abs{F}^p\,\dd\sigma_h
		\le\delta\norm{\nabla_hF}_{L^p(B_{3/2}^+)}^p
		+C\delta^{-N}\norm{F}_{L^p(B_{3/2}^+)}^p,
		\]
		for a fixed $N>0$. Setting $\delta=(2C_0m^p)^{-1}$ in
		\eqref{positive-boundary-caccioppoli}, we absorb the gradient term and send
		$k\to\infty$ to obtain
		\begin{equation}
			\int_{B_{3/2}^+}\abs{\nabla_h(\eta u^m)}_h^p\,\dd v_h
			\le Cm^{p(N+1)}\int_{B_{3/2}^+}
			u^{mp}\bigl(\abs{\nabla_h\eta}_h^p+\eta^p\bigr)\,\dd v_h,
		\end{equation}
		whenever $u\in L^{mp}(\supp\eta)$.
		By Sobolev's inequality and Moser iteration starting at
		$mp=p^*$,
		\[
		\norm{u}_{L^\infty(B_1^+)}
		\le C\norm{u}_{L^{p^*}(B_{3/2}^+)}
		\le C\norm{u}_{L^{p^*}(B_2^+)}.
		\]
		
		To choose $\varepsilon_0$ independently of $U,V$, we apply
		\eqref{appendix:bounded-trace} on $\mathcal M$ in the first absorption step.
		Since $C_0$ depends only on $p,K_0$, $\varepsilon_0$ depends only on
		$\mathcal M,g,p,K_0$.
		A finite covering then gives \eqref{positive-small-mass-bound}.
	\end{proof}
	
	\subsection{Perturbation estimates}\label{appendix:radial-expansions}
	
	We derive the perturbation estimates used in the barrier constructions in Section~\ref{review:sec:positive}.
	
	Fix $P\in\partial\mathcal M$, and let $\Phi_P\colon \overline{B_{r_*}^+}\to\mathcal{M}$ denote the Fermi parametrization from Lemma~\ref{manifold:fermi-structure}. For $x=(y,t)\ne0$, set $r\coloneqq \abs{x}$ and $\omega\coloneqq x/r$.
	
	Recall that $\alpha=(n-p)/(p-1)$. Let $\mathscr L$ denote the linearization of the Euclidean $p$-Laplacian
	$\Delta_p$ at $r^{-\alpha}$, i.e.,
	\[
	(\mathscr{L}\psi)(x)\coloneqq\alpha^{p-2}\div\Bigl(r^{-(\alpha+1)(p-2)}
	\bigl[I+(p-2)\omega\otimes\omega\bigr]\nabla\psi(x)\Bigr)
	\]
	for any function $\psi$ of class $C^2$ near $x$.
	
	A direct computation gives, for $k\in\mathbb R$ and $\varphi\in C^\infty(S^{n-1})$,
	\begin{equation}\label{review:original-linearization-formulas}
		\mathscr{L}\bigl(r^{-\alpha+k}\varphi\bigr)
		=\alpha^{p-2}r^{-n+k}
		\Bigl((p-1)k(k-\alpha)\varphi+\Delta_{S^{n-1}}\varphi\Bigr).
	\end{equation}
	
	\begin{lemma}\label{manifold:radial-error}
		Let $P\in\partial \mathcal{M}$, $0<R<\rho\le r_*$,
		$\psi\in C^2(B_\rho^+\setminus\overline{B_R^+})$, and
		$\eta\colon(R,\rho)\to[0,\infty)$.
		\begin{enumerate}[label=(\roman*),leftmargin=*]
			\item If
			\[
			\sum_{m=0}^2r^{\alpha+m}\abs{\nabla^m\psi}\le\eta(r)\le\alpha/2,
			\quad\text{in }B_\rho^+\setminus\overline{B_R^+},
			\]
			then
			\begin{equation}\label{review:original-barrier-error}
				\abs{\Delta_{p,\Phi_P^*g}(r^{-\alpha}+\psi)-\mathscr{L}\psi}
				\le Cr^{-n}\bigl(\eta(r)^2+r\bigr),
				\quad\text{in }B_\rho^+\setminus\overline{B_R^+},
			\end{equation}
			where $C=C(\mathcal M,g,p)>0$.
			\item Fix $0<s<\alpha$. If
			\[
			\sum_{m=0}^2r^{s+m}\abs{\nabla^m\psi}\le\eta(r)\le s/2,
			\quad\text{in }B_\rho^+\setminus\overline{B_R^+},
			\]
			then
			\begin{equation}\label{v10:radial-rough-error}
				\abs{\Delta_{p,\Phi_P^*g}(r^{-s}+\psi)-\Delta_pr^{-s}}
				\le C_s\bigl(\eta(r)+r\bigr)r^{-s(p-1)-p},
				\quad\text{in }B_\rho^+\setminus\overline{B_R^+},
			\end{equation}
			where $C_s=C_s(\mathcal M,g,p)>0$.
		\end{enumerate}
	\end{lemma}
	\begin{proof}
		By Lemma~\ref{manifold:fermi-structure}, for every $F\in C^2(B_\rho^+\setminus\overline{B_R^+})$,
		\begin{equation}\label{manifold:operator-difference}
			\abs{\Delta_{p,\Phi_P^*g}F-\Delta_pF}(x)
			\le C\Bigl(r\abs{\nabla F(x)}^{p-2}\abs{\nabla^2F(x)}+\abs{\nabla F(x)}^{p-1}\Bigr)
		\end{equation}
		at every point where $\nabla F(x)\ne0$, with $C=C(\mathcal{M},g,p)$.
		
		For (i), set $f\coloneqq r^{-\alpha}$. The hypothesis gives
		\[
		\frac{\alpha}{2}r^{-\alpha-1}\le\abs{\nabla f+\tau \nabla\psi}
		\le\frac{3\alpha}{2}r^{-\alpha-1},
		\qquad 0\le\tau\le1.
		\]
		Since $\Delta_pf=0$, we use the Taylor expansion of $\xi\mapsto\abs{\xi}^{p-2}\xi$
		at $\nabla f$ to obtain
		\[
		\begin{aligned}
			\abs{\Delta_p(f+\psi)-\mathscr{L}\psi}
			&\le C\Bigl(\abs{\nabla f}^{p-4}\abs{\nabla\psi}^2\abs{\nabla^2f}
			+\abs{\nabla f}^{p-3}\abs{\nabla\psi}\,\abs{\nabla^2\psi}\Bigr)\\
			&\le C\eta(r)^2r^{-n},
		\end{aligned}
		\]
		where we used  $(\alpha+1)(p-1)+1=n$. Since
		$\abs{\nabla^2(f+\psi)}\le Cr^{-\alpha-2}$, we use \eqref{manifold:operator-difference} to obtain
		\[
		\abs{\Delta_{p,\Phi_P^*g}(f+\psi)-\Delta_p(f+\psi)}\le Cr^{1-n}.
		\]
		Combining these estimates proves \eqref{review:original-barrier-error}.
		
		For (ii), the hypothesis gives
		\[
		\frac{s}{2}r^{-s-1}\le\abs{\nabla(r^{-s}+\tau\psi)}
		\le\frac{3s}{2}r^{-s-1},\qquad 0\le\tau\le1.
		\]
		The mean value theorem therefore yields
		\[
		\abs{\Delta_p(r^{-s}+\psi)-\Delta_pr^{-s}}
		\le C\eta(r)r^{-s(p-1)-p}.
		\]
		Applying \eqref{manifold:operator-difference} to $F=r^{-s}+\psi$
		bounds the metric error by $Cr^{1-s(p-1)-p}$.
		Adding the two errors proves \eqref{v10:radial-rough-error}.
	\end{proof}

	\bigskip
	\begingroup
	\small
	\noindent\textsc{Qinfeng Jiang}\\
	School of Mathematical Sciences,\\
	Beijing Normal University, Beijing 100875, China\\
	\textit{Email address:}
	\href{mailto:202531130031@mail.bnu.edu.cn}{\nolinkurl{202531130031@mail.bnu.edu.cn}}
	
	\medskip
	\Needspace{5\baselineskip}
	\noindent\textsc{Xuanlin Shu}\\
	Beijing International Center for Mathematical Research,\\
	Peking University, Beijing 100871, China\\
	\textit{Email address:}
	\href{mailto:xuanlin@pku.edu.cn}{\nolinkurl{xuanlin@pku.edu.cn}}
	
	\medskip
	\noindent\textsc{Hua-Yang Wang}\\
	School of Mathematical Sciences, Laboratory of Mathematics and Complex Systems, MOE,\\
	Beijing Normal University, Beijing 100875, China\\
	\textit{Email address:}
	\href{mailto:wanghuayang@amss.ac.cn}{\nolinkurl{wanghuayang@amss.ac.cn}}
	\endgroup
\end{document}